\documentclass[11pt,reqno]{amsart}
\usepackage[margin=1.12in,headheight=14pt]{geometry}
\usepackage{amssymb,mathtools,booktabs,microtype,xcolor}
\definecolor{ink}{HTML}{164E63}
\usepackage[colorlinks,linkcolor=ink,citecolor=ink,urlcolor=ink]{hyperref}
\newtheorem{thm}{Theorem}[section]
\newtheorem{prop}[thm]{Proposition}
\newtheorem{lem}[thm]{Lemma}
\newtheorem{cor}[thm]{Corollary}
\theoremstyle{definition}

\newcommand{\kk}{\Bbbk}
\newcommand{\F}{\mathbb F}
\newcommand{\A}{\mathbb A}
\newcommand{\g}{\mathfrak{gl}_N}
\newcommand{\m}{\mathfrak m}
\newcommand{\HH}{\mathcal H}
\newcommand{\cD}{\mathcal D}
\newcommand{\MD}{\operatorname{MD}}
\newcommand{\Disc}{\operatorname{Disc}}
\newcommand{\trd}{\operatorname{trd}}
\newcommand{\Tr}{\operatorname{Tr}}
\newcommand{\Spec}{\operatorname{Spec}}
\newcommand{\rk}{\operatorname{rank}}
\newcommand{\AS}{\operatorname{AS}}
\newcommand{\doteqs}{\mathrel{\dot=}}
\allowdisplaybreaks
\title[Poisson orders, discriminants and representations of truncated shifted Yangians]{Poisson orders, discriminants and representations of truncated shifted Yangians}
\newcommand{\W}{\mathcal W}
\newcommand{\FF}{\mathbb F}

\newcommand{\Mat}{\operatorname{Mat}}
\newcommand{\Hom}{\operatorname{Hom}}

\newcommand{\GL}{\operatorname{GL}}
\newcommand{\gl}{\mathfrak{gl}}

\author{Bach Nguyen}
\address{Xavier University of Louisiana, New Orleans, Louisiana, U.S.A.}
\email{bnguye22@xula.edu}
\author{Prasad Senesi}
\address{Baltimore, Maryland, U.S.A.}
\email{senesi2007@gmail.com}
\thanks{B. N. has been supported by an AMS-Simons PUI grant.}
\hypersetup{pdfauthor={Bach Nguyen and Prasad Senesi},pdftitle={Poisson orders, discriminants and representations of truncated shifted Yangians}}
\begin{document}
\begin{abstract}
For a type $A$ modular finite $W$-algebra we compare the discriminant over its natural $p$-center with the modified discriminant ideals over its full center. The first is a power of the characteristic-polynomial discriminant, computed by a trace tower in every characteristic. For nonregular nilpotents the radical of the top full-center ideal is an intersection of codimension-three Poisson primes indexed by nonzero prime-field differences up to sign. We interpret the Kac--Weisfeiler divisibility factor for simple modules as the square root of the colength of a Poisson core. For subregular nilpotents we compute the modified discriminant ideals after a finite \'etale base change and identify the contribution of each simple module to the reduced trace. For arbitrary pyramids we express all modified discriminant ideals as minors of a single matrix. We relate the specialized rank to free summands on a central fiber and compute the coefficients of the simple traces using baby Verma multiplicities modulo $p$. A comparison of trace minors over completed centers yields primary decompositions for separated double eigenvalues. In the completed subregular model we determine all associated primes from cyclic distances.
\end{abstract}
\maketitle
\tableofcontents
\section{Introduction}
Let $\kk$ be an algebraically closed field of characteristic $p>0$. For an associative algebra that is finitely generated as a module over its center, a fundamental problem is to determine how the dimensions of its irreducible representations vary with the central character. Discriminants and discriminant ideals provide a way to study this problem by relating the ranks of specialized trace pairings to the dimensions of irreducible representations \cite{BY}. When the center carries a compatible Poisson structure, one can also use its Poisson geometry to study the loci where these dimensions drop.

In this article, we investigate these questions for the type $A$ modular finite $W$-algebra
\[
 \mathcal{W}=U(\g,e),
\]
where $e\in\g$ is nilpotent, through its realization as a truncated shifted Yangian. The algebra $\mathcal{W}$ is module-finite over two natural central subalgebras, its $p$-center $C=Z_p(\mathcal{W})$ and its full center $Z=Z(\mathcal{W})$. The spectrum of $C$ identifies with the Frobenius twist of a transverse slice to the nilpotent orbit of $e$. A point of $\Spec Z$ above a given $p$-character specifies additional Harish--Chandra parameters. We study how the geometry of the finite morphism
\[
 \pi\colon\Spec Z\longrightarrow\Spec C
\]
relates to the dimensions of irreducible $\mathcal{W}$-modules.

More precisely, in the matrix convention of Section~2, the Artin--Schreier map $t\mapsto t^p-t$ sends the multiset of Harish--Chandra roots to the multiset of eigenvalues of the matrix representing the $p$-central point. Two occurrences of the same eigenvalue may therefore come from equal roots or from distinct roots whose difference belongs to $\F_p^\times$. The $p$-character alone does not distinguish these possibilities. This leads to three questions.
\begin{enumerate}
\item For which $p$-characters does the trace pairing of $\mathcal{W}$ over $C$ degenerate?
\item Which full central characters above a given $p$-character support irreducible representations of dimension strictly smaller than the PI degree of $\mathcal{W}$?
\item How do the higher trace minors vanish where several components meet, and which simple modules contribute to their ranks?
\end{enumerate}

The approach of Nguyen, Trampel and Yakimov \cite{NTY} relates discriminants of specializations to Poisson prime ideals. In our setting the choice of trace is essential. To see why, recall that $\mathcal W$ is free of finite rank over $C$. Each $u\in\mathcal W$ defines a $C$-linear map $L_u$ on $\mathcal W$ by $L_u(v)=uv$. The regular trace of $u$ over $C$ is the trace of the matrix of $L_u$ in any $C$-basis of $\mathcal W$. One might therefore use the pairing $(u,v)\mapsto\Tr_C(L_{uv})$ to answer the first question. The difficulty is that this pairing is identically zero whenever $\mathcal W$ is noncommutative.

The reason is already visible for matrices. Let $M$ be a $d\times d$ matrix over a field and write a second matrix $B$ in terms of its columns $b_1,\ldots,b_d$. Then
\[
 B=[\,b_1\ \cdots\ b_d\,]
 \quad\Longrightarrow\quad
 MB=[\,Mb_1\ \cdots\ Mb_d\,].
\]
Thus, if we list the entries of $B$ one column at a time, the matrix of the linear map $B\mapsto MB$ is block diagonal with $d$ copies of $M$ on the diagonal. Its trace is $d\,\operatorname{tr}(M)$. In characteristic $p$, this trace is zero whenever $p$ divides $d$, even if $\operatorname{tr}(M)$ is nonzero.

To apply this calculation, let $D$ be the dimension of the space $\g^e$ of matrices commuting with $e$. Over a suitable extension of the fraction field of $Z$, the algebra $\mathcal W$ becomes a full matrix algebra of size $d=p^{(D-N)/2}$, the PI degree of $\mathcal W$. If $u$ corresponds to the matrix $M$, its \emph{reduced trace} $\trd(u)$ is the ordinary matrix trace $\operatorname{tr}(M)$. This value belongs to $Z$. To obtain a value in $C$, we take one further trace. For $z\in Z$, let $\Tr_{Z/C}(z)$ be the trace of multiplication by $z$ on the free $C$-module $Z$. The column calculation and transitivity of trace give
\[
 \Tr_C(L_u)=d\,\tau(u),\qquad
 \tau(u)=\Tr_{Z/C}\bigl(\trd(u)\bigr).
\]
When $D>N$, the integer $d$ is a positive power of $p$, so the factor $d$ vanishes in $\kk$. This explains why we use $(u,v)\mapsto\tau(uv)$ over the $p$-center. For the second question we use $(u,v)\mapsto\trd(uv)$ over $Z$, so that we can evaluate the pairing separately at each full central character above the same $p$-character.

\subsection*{The discriminant over the $p$-center}
Choose a basis $w_1,\ldots,w_m$ of $\mathcal W$ over $C$, where $m=p^D$. The matrix of our first pairing in this basis is
\[
 G=\bigl(\tau(w_iw_j)\bigr)_{1\le i,j\le m}.
\]
Its entries are functions on $\Spec C$. Evaluating them at a point $x$ gives a matrix $G(x)$ over $\kk$. The pairing degenerates at $x$ precisely when some nonzero vector pairs to zero with every vector, or equivalently, when $\det G(x)=0$. A change of basis multiplies $\det G$ by the square of a unit of $C$. Since $C$ is a polynomial ring, this amounts to multiplication by a nonzero scalar. We call $\det G$ the discriminant of $\mathcal W$ over $C$ with respect to $\tau$.

We can compute this determinant using only the eigenvalues of the $N\times N$ matrix $X$ representing $x$ as in Section~2. List them as $\beta_1,\ldots,\beta_N$, counting multiplicities.

The characteristic polynomial $D_X$ and its discriminant are given by
\[
 D_X(z)=\prod_{i=1}^N(z-\beta_i),\qquad
 \Disc_z D_X=\prod_{i<j}(\beta_i-\beta_j)^2.
\]
For $N\ge2$, Theorem~\ref{main} gives
\[
 \operatorname{disc}(\mathcal W/C,\tau)
 \doteqs \bigl(\Disc_z D_X\bigr)^{p^{D-1}(p-1)/2},
\]
where $\doteqs$ denotes equality up to a nonzero scalar. The product formula answers the first question. The pairing degenerates exactly when two eigenvalues coincide.

The exponent records how often the repeated-eigenvalue equation occurs in the determinant. For odd $p$, $\Disc_z D_X$ is already a reduced equation for this hypersurface. In characteristic two, interchanging two roots leaves $\prod_{i<j}(\beta_i-\beta_j)$ unchanged because $-1=1$. This product is therefore a polynomial in the coefficients of $D_X$, and its square is $\Disc_z D_X$. The multiplicity along the reduced hypersurface is consequently $2^{D-1}$ when $p=2$ (Proposition~\ref{prime}).

\subsection*{The discriminant over the full center}
Consider the simplest example, $e=0$ in $\mathfrak{gl}_2$, so that $\mathcal W=U(\mathfrak{gl}_2)$ and $d=p$. Compare the two matrices
\[
 X_1=\begin{pmatrix}\beta&1\\0&\beta\end{pmatrix},
 \qquad
 X_2=\begin{pmatrix}\beta&0\\0&\beta\end{pmatrix}.
\]
Both have characteristic polynomial $(z-\beta)^2$, so the first pairing degenerates at both points. They differ in the dimension of the $\beta$-eigenspace. For $X_1$ it is one, and for $X_2$ it is two. This distinction affects the dimensions of simple modules.

To specify a full central character over either matrix, choose an unordered pair of Harish--Chandra roots that map to $\beta$ under $t\mapsto t^p-t$. If $t$ is one solution of $t^p-t=\beta$, all solutions are $t+a$ with $a\in\F_p$. Thus we may write the pair as $t,t+a$, allowing $a=0$. Above $X_1$ every choice gives a simple module of dimension $p$. Above $X_2$ the equal pair $t,t$ still gives a simple module of dimension $p$, but the pair $t,t+a$ with $a\ne0$ gives two simple modules of smaller dimensions.

In general, a full central character $y$ consists of $X$ and a monic polynomial $Q$ whose roots are the Harish--Chandra parameters. By the criterion recalled in Section~6, $y$ supports a simple module of dimension less than $d$ precisely when there exists an eigenvalue $\beta$ satisfying both of the following conditions.
\begin{enumerate}
\item The eigenspace $\ker(X-\beta I_N)$ has dimension at least two. Equivalently, $X$ has at least two Jordan blocks for $\beta$.
\item At least two distinct roots of $Q$ map to $\beta$ under the Artin--Schreier map.
\end{enumerate}
The two conditions must hold for the same eigenvalue. The characters satisfying this criterion form the non-Azumaya locus of $\mathcal W$.

To describe this locus by equations, we use the second pairing. For each $j\ge1$, let $\MD_j(\mathcal W/Z,\trd)$ be the ideal of $Z$ generated by the determinants
\[
 \det\bigl(\trd(u_i v_k)\bigr)_{1\le i,k\le j},
 \qquad u_1,\ldots,u_j,v_1,\ldots,v_j\in\mathcal W.
\]
The two lists of elements may be chosen independently. Thus all these determinants vanish at $y$ exactly when the specialized pairing has rank less than $j$. The generic rank is $d^2$, the dimension of the space of $d\times d$ matrices. By \cite{BY}, the zero set of the top ideal $\MD_{d^2}(\mathcal W/Z,\trd)$ is the non-Azumaya locus.

How many irreducible components does this zero set have? If $t$ and $t'$ are distinct lifts of $\beta$, then $(t'-t)^p=t'-t$, so their difference belongs to $\F_p^\times$. Interchanging the roots changes the sign of the difference. For each sign class $a$, let $\cD_a$ be the locus where the two conditions above hold with a pair of lifts differing by $\pm a$. For nonregular $e$, Theorem~\ref{components} gives
\[
 \sqrt{\MD_{d^2}(\mathcal W/Z,\trd)}
 =\bigcap_{a\in\F_p^\times/\{\pm1\}} I(\cD_a).
\]
Each $\cD_a$ is irreducible of codimension three, and its defining prime ideal is stable under the Poisson bracket. No component can be omitted. Hence there are $(p-1)/2$ components for odd $p$ and one for $p=2$. For regular $e$ the top ideal is the unit ideal. This explains how the first pairing can degenerate along an entire hypersurface while the second retains full rank above most points of that hypersurface.

\subsection*{Simple dimensions and higher discriminants}
Taking the radical in the preceding formula tells us where the rank drops. To measure the drop we ask which smaller minors remain nonzero. Return to $U(\mathfrak{gl}_2)$ and the scalar matrix $X_2$. For a nonzero difference choose its integer representative $1\le a\le p-1$. The two simple modules have dimensions $a$ and $p-a$. The reduced trace specializes to the sum of their ordinary traces, and the two matrix algebras contribute respectively $a^2$ and $(p-a)^2$ to the rank. Thus
\[
 r_a=a^2+(p-a)^2.
\]
For example, when $p=5$, a difference of $\pm1$ gives dimensions $1,4$ and rank $17$, whereas a difference of $\pm2$ gives dimensions $2,3$ and rank $13$. The first modified discriminant ideal vanishing at the character is therefore $\MD_{18}$ in the first case and $\MD_{14}$ in the second.

Corollary~\ref{gl2} determines the ideals themselves. For $1\le j\le p^2$,
\[
 \MD_j(U(\mathfrak{gl}_2)/Z,\trd)
 =\prod_{a\in\F_p^\times/\{\pm1\}}
 I(\cD_a)^{\max\{0,j-r_a\}}.
\]
For instance, in characteristic five the top ideal is $I(\cD_1)^8 I(\cD_2)^{12}$. Passing to the radical would lose both exponents.

For subregular $e$ of Jordan type $(N-1,1)$, the two dimensions in the example admit a useful interpretation. Arrange the elements of $\F_p$ around a circle in the order $0,1,\ldots,p-1$. In the presentation of Section~12, the generators $E$ and $F$ move between consecutive vertices in opposite directions. If either $E^p$ or $F^p$ acts by a nonzero scalar, there is a unique simple module of dimension $p$. Otherwise, after choosing the parameter $s$ of Section~12, cut the edge from $i$ to $i+1$ whenever $Q(-s-i)=0$. A repeated root at one position makes just one cut. Each resulting path gives one simple module, and its dimension is the number of vertices in that path (Theorem~\ref{gaps}). Two cuts separated by $a$ steps give exactly the lengths $a$ and $p-a$. Theorem~\ref{ideals} computes all the modified discriminant ideals after the finite \'etale extension obtained by adjoining $s$.

\subsection*{The higher ideals for arbitrary pyramids}
Write $J_j=\MD_j(\mathcal W/Z,\trd)$. Two features of the problem complicate the passage from the preceding example to general pyramids. First, the full center need not be smooth at the character of interest. Second, a composition multiplicity divisible by $p$ disappears from the trace. We address these issues separately.

Let $w_1,\ldots,w_M$ be a basis of $\mathcal W$ over $C$. Each coefficient of $Q$ acts by a matrix on this basis. The Artin--Schreier equations for these coefficients give a multivariate B\'ezoutian, a determinant of divided differences. Evaluating it on the multiplication matrices produces a single matrix $\mathcal M$ over $Z$. Theorem~\ref{global} shows that
\[
 J_j=I_j(\mathcal M)
\]
for every $j$, where $I_j$ denotes the ideal of $j$-minors. The calculation uses an auxiliary perfect pairing for $Z/C$ which remains perfect even where the multiplication trace degenerates.

For a point $y$ over $x\in\Spec C$, let $A_y$ and $M_y$ be the local factors at $y$ of $Z/\m_x Z$ and $\mathcal W/\m_x\mathcal W$, respectively. The specialized rank is the number of free copies of $A_y$ that split off $M_y$ (Corollary~\ref{free}). Alternatively, take the baby Verma module $Z_\eta(\lambda_0)$ associated to the character as in Proposition~\ref{baby}. For a simple module $V$ write $L_V$ for its correspondent under the reduced Skryabin equivalence. The coefficient of its ordinary trace is
\[
 c_V=[Z_\eta(\lambda_0):L_V]\pmod p.
\]
For instance, at the zero $2$-character of $\gl_3$ with highest weight zero, the multiplicities are $2,1,1$. The one-dimensional simple contributes zero. The specialized pairing has rank $18$ although the semisimple quotient has dimension $19$.

\subsection*{Intersections and embedded components}
Theorem~\ref{comparison} expresses the ideals of minors of the completed trace pairing in terms of the tensor product of the pairings attached to the distinct eigenvalues of $X$, with an explicit matrix factor. The comparison uses the slice realization and induced central coordinates specified in Sections~2 and~10. It gives formulas at intersections where the radical of the top ideal alone cannot determine smaller minors.

For example, take the $(2,2)$ rectangle in characteristic five with two scalar eigenvalue blocks and lift differences $1$ and $2$. If $P,Q'$ are the two local branch ideals, the first proper ideal is $J_{222}=P+Q'$ in the completion. Further along the sequence we obtain
\[
 J_{430}=P^5\cap (Q')^{105}\cap(P+Q')^{209}.
\]
The third component is embedded. At the top size the product $P^{200}(Q')^{300}$ suffices.

In the subregular case, suppose that both central shift powers vanish and that there are $q\ge2$ distinct cuts. For a subset $S$ of at least two cuts, the prime $H_S$ requires the two shift parameters and the evaluations at those cuts to vanish. Retaining only $S$ gives paths of lengths $a_\nu(S)$. For the unamplified completed algebra Theorem~\ref{allcuts} gives
\[
 \operatorname{Ass}_R(R/J_jR)=
 \left\{H_S: |S|\ge2,\quad j>\sum_\nu a_\nu(S)^2\right\}.
\]
At top size there are $2^q-q-1$ associated primes. The pairs give the minimal primes, while every larger subset contributes an embedded prime.

\subsection*{Poisson cores and divisibility}
There is also information about simple dimensions that can be read directly from a $p$-central point $x$. Let $\m_x$ be the ideal of functions in $C$ vanishing at $x$. Its Poisson core $\mathcal P_C(\m_x)$ is the largest ideal contained in $\m_x$ that is stable under taking Poisson brackets with elements of $C$. Since $\{f^p,g\}=0$ in characteristic $p$, the core contains $f^p$ for every $f\in\m_x$. Its zero set therefore consists of $x$ alone. The quotient by the core remembers more than this single point.

Indeed, put $r=D-\dim\g^X$, where $\g^X$ is the space of matrices commuting with $X$. In local coordinates along the symplectic subvariety through $x$ used in Section~3, the quotient by the core has the form
\[
 \kk[t_1,\ldots,t_r]/(t_1^p,\ldots,t_r^p).
\]
Each exponent in a basis monomial can take the $p$ values $0,\ldots,p-1$, so the quotient has dimension $p^r$. Corollary~\ref{core-divisibility} identifies the square root of this colength with the Kac--Weisfeiler divisibility factor. Every simple module $V$ above $x$ satisfies
\[
 \sqrt{\dim_\kk C/\mathcal P_C(\m_x)}=p^{r/2}\mid\dim_\kk V.
\]
For the matrices $X_1$ and $X_2$ above, the centralizers have dimensions two and four, respectively. Since $D=4$, the divisibility factors are $p$ and $1$. Since no simple dimension exceeds the PI degree $p$, every simple module above $X_1$ has dimension $p$, whereas above $X_2$ we need the additional information supplied by the Harish--Chandra roots.

The description of the full center and the pointwise smoothness criterion come from \cite{SZ26,I}. Our first question about the full center concerns the irreducible components of the resulting degeneracy locus. We then determine how the ideals themselves behave along and between these components. This distinction matters even in the example of $J_{430}$ above, since the two individual orders do not determine the order at the intersection.

\subsection*{Organization and scope}
Section~2 recalls the center and Poisson comparison results of \cite{I} and introduces the trace pairings. After the Poisson core calculation in Section~3, Sections~4 and~5 compute the discriminant over $C$ in two steps. We first compute the discriminant of the commutative extension $C\subset Z$ using the Artin--Schreier map on roots. We then show that each irreducible factor occurs in the discriminant of $\mathcal W$ over $C$ with its multiplicity multiplied by $d^2$. Section~6 proves the decomposition over $Z$. For a two-row rectangle, Section~7 constructs each component at level $m$ from the full central spectrum at level $m-1$ by adjoining a pair of lifts. Sections~8 and~9 construct the matrix of higher ideals and identify the specialized trace coefficients. Section~10 proves the completed comparison. Section~11 applies it to separated double eigenvalues. Sections~12 and~13 prove the cyclic description of the subregular ideals and their associated primes. The rank-two example of Section~9 uses the independent presentation proved in Section~12.

\section{Modular Yangians and Poisson trace orders}
\subsection{Geometric input}
We recall the two descriptions of $\mathcal W$ used in this paper, following \cite[Sects.~2, 9 and 11]{I}. The Yangian is attached to $\mathfrak{gl}_n$, whereas the nilpotent element defining the finite $W$-algebra belongs to $\g$. The same pyramid determines both integers. It has $n$ rows and $N$ boxes.

\smallskip
\noindent\textbf{The Yangian.}
The Yangian $Y_n=Y(\mathfrak{gl}_n)$ is the unital associative $\kk$-algebra generated by $T_{ij}^{(r)}$ for $1\le i,j\le n$ and $r\ge1$. Arrange the generators into an $n\times n$ matrix $T(u)$ of formal series with entries
\[
 T_{ij}(u)=\delta_{ij}+\sum_{r\ge1}T_{ij}^{(r)}u^{-r}.
\]
The defining relations, called the RTT relations, are the coefficients of the identities
\[
 (u-v)[T_{ij}(u),T_{kl}(v)]
 =T_{kj}(u)T_{il}(v)-T_{kj}(v)T_{il}(u).
\]
For example, comparing the coefficients of $u^0v^{-1}$ gives
\[
 [T_{ij}^{(1)},T_{kl}^{(1)}]
 =\delta_{kj}T_{il}^{(1)}-\delta_{il}T_{kj}^{(1)}.
\]
These are precisely the commutation relations of the matrix units of $\mathfrak{gl}_n$. The index $n$ in $Y_n$ records the size of $T(u)$.

\smallskip
\noindent\textbf{The pyramid, the shift and the truncation.}
Let $e\in\g$ be nilpotent with Jordan block sizes $\ell_1\le\cdots\le\ell_n$, so that $N=\sum_i\ell_i$. Choose a pyramid with one row of length $\ell_i$ for each block. Its width is $l=\ell_n$. For $i<j$, let $s_{ij}$ and $s_{ji}$ count the boxes by which row $j$ extends beyond row $i$ on the right and on the left, respectively. Set $s_{ii}=0$. The resulting shift matrix $\sigma=(s_{ij})$ satisfies
\[
 s_{ij}+s_{ji}=\ell_j-\ell_i\quad(i<j),\qquad
 \ell_i=l-s_{in}-s_{ni}.
\]

To describe the effect of the shift, factor $T(u)=F(u)D(u)E(u)$, where $F(u)$ and $E(u)$ are lower and upper unitriangular, respectively, and $D(u)$ is diagonal. This Gauss factorization exists since $T(u)$ has constant term $I_n$. Write $D_i^{(r)}$, $E_i^{(r)}$ and $F_i^{(r)}$ for the coefficients of $u^{-r}$ in the entries $D_{ii}(u)$, $E_{i,i+1}(u)$ and $F_{i+1,i}(u)$, respectively. The shifted Yangian $Y_n(\sigma)$ is the subalgebra of $Y_n$ generated by
\[
 D_i^{(r)}\ (r>0),\qquad
 E_i^{(r)}\ (r>s_{i,i+1}),\qquad
 F_i^{(r)}\ (r>s_{i+1,i}),
\]
where $1\le i\le n$ for the diagonal generators and $1\le i<n$ for the other two families. Thus the shift specifies which initial coefficients of the two off-diagonal families to omit. The truncation is a separate operation. Following \cite[Sect.~3]{GT}, we take the quotient
\[
 Y_{n,l}(\sigma)=Y_n(\sigma)\big/
 \big\langle D_1^{(r)}\mid r>\ell_1\big\rangle
\]
by the indicated two-sided ideal. The level $l$ measures the longest row. The cutoff for the first diagonal series is the length of the first row, namely $\ell_1=l-s_{1n}-s_{n1}$. For instance, a left-aligned pyramid with row lengths $(1,2)$ has level two and $s_{12}=1$, $s_{21}=0$. Here the quotient kills $D_1^{(r)}$ for $r>1$.

\smallskip
\noindent\textbf{The modular finite $W$-algebra.}
We now use the same pyramid to construct an algebra from $\mathfrak g=\g$ and $e$. Choose a Jordan basis indexed by the boxes so that $e$ sends each vector to its left neighbor and kills the leftmost vector in each row. If $c(a)$ is the column of box $a$, give the matrix unit $e_{ab}$ degree $2(c(b)-c(a))$. Then $e$ has degree two. Write $\mathfrak g(j)$ for the subspace of degree $j$ and set
\[
 \mathfrak p=\bigoplus_{j\ge0}\mathfrak g(j),\qquad
 \mathfrak m=\bigoplus_{j<0}\mathfrak g(j),\qquad
 \chi(x)=\operatorname{tr}(ex)\quad(x\in\mathfrak m).
\]
The functional $\chi$ vanishes on $[\mathfrak m,\mathfrak m]$ by degree considerations. Hence it defines a one-dimensional representation of $\mathfrak m$. Let $I_\chi$ be the left ideal of $U(\mathfrak g)$ generated by $x-\chi(x)1$ for $x\in\mathfrak m$. Ordering a basis of $\mathfrak p$ before a basis of $\mathfrak m$ in the Poincar\'e--Birkhoff--Witt theorem gives a vector space decomposition
\[
 U(\mathfrak g)=U(\mathfrak p)\oplus I_\chi.
\]
Denote projection onto the first summand by $\operatorname{pr}_\chi$. Concretely, once the factors from $\mathfrak m$ have been moved to the right, the projection replaces each such factor $x$ by the scalar $\chi(x)$.

Let $M_e=1+\mathfrak m$ be the corresponding unipotent subgroup of $GL_N$. Following \cite{GTM,GT}, we define the modular finite $W$-algebra by
\[
 \mathcal W=U(\mathfrak g,e)
 =\{u\in U(\mathfrak p)\mid
 \operatorname{pr}_\chi(\operatorname{Ad}(g)u)=u
 \text{ for all }g\in M_e\}.
\]
The twist consists of applying the projection after conjugation. In characteristic $p$ the definition uses invariance under the whole group $M_e$. For $e=0$ the pyramid has a single column, so $\mathfrak m=0$, the group is trivial and $\mathcal W=U(\mathfrak{gl}_N)$.

\smallskip
\noindent\textbf{Comparison and the rectangular example.}
The modular Brundan--Kleshchev isomorphism of \cite[Theorem~3.1(a)]{GT} takes the form
\[
 \phi\colon Y_{n,l}(\sigma)\xrightarrow{\ \sim\ }U(\mathfrak{gl}_N,e),
 \qquad l=\ell_n,\qquad N=\ell_1+\cdots+\ell_n.
\]
In particular, the notation $Y_{n,l}(\sigma)$ of \cite{I} agrees with $Y_{n,\ell_n}(\sigma)$ here. If the pyramid is a rectangle with $n$ rows of length $m$, then $\sigma=0$, $l=m$ and $N=mn$. Writing $Y_n^{(m)}$ for the level-$m$ truncation of $Y_n$, we obtain
\[
 Y_n^{(m)}\simeq U(\mathfrak{gl}_{mn},e),
 \qquad e\text{ of Jordan type }(m^n).
\]
For example, two rows of length three give $Y_2^{(3)}\simeq U(\mathfrak{gl}_6,e)$ with $e$ of type $(3,3)$. The generating matrix $T(u)$ is $2\times2$, while $e$ acts on a six-dimensional space. Each of the three columns has two boxes, so the block diagonal Levi subalgebra $\mathfrak g(0)$ is $\mathfrak{gl}_2^{\oplus3}$. This explains the three factors in the Miura homomorphism $Y_2^{(3)}\to U(\mathfrak{gl}_2)^{\otimes3}$ of \cite[Sect.~11]{I}.

\smallskip
\noindent\textbf{The dimension of the centralizer.}
We will use the number $D=\dim\g^e$, where $\g^e=\{Y\in\g:Ye=eY\}$. It can be read directly from the row lengths. Indeed, regard $\kk^N$ as a $\kk[t]$-module by letting $t$ act as $e$. Its summands are the modules $\kk[t]/(t^{\ell_i})$. A map from the $j$th summand to the $i$th is determined by the image of $1$, which can be any element killed by $t^{\ell_j}$. The space of choices has dimension $\min(\ell_i,\ell_j)$. Summing over all ordered pairs gives
\[
 D=\sum_{i,j=1}^n\min(\ell_i,\ell_j)
   =N+2\sum_{i<j}\min(\ell_i,\ell_j).
\]
In particular, $(D-N)/2$ is a nonnegative integer. For a single row $D=N$, while for $e=0$ all rows have length one and $D=N^2$.

\smallskip
\noindent\textbf{The $p$-center and the transverse slice.}
Put $C=Z_p(\mathcal W)$ and $S=\Spec C$. To explain the geometry of $S$, identify $\g$ with its dual by the trace pairing $(Y,Y')\mapsto\operatorname{tr}(YY')$. The tangent space to the conjugacy orbit of $e$ at $e$ is $[\g,e]$. It consists of the infinitesimal changes of $e$ obtained by changing basis. The good transverse slice $\mathcal S$ used in \cite{I} is an affine space through $e$ with
\[
 \g=[\g,e]\oplus T_e\mathcal S.
\]
The map $Y\mapsto[Y,e]$ has kernel $\g^e$, so the slice has dimension $D$. The $p$-center theorem identifies $S$ with the Frobenius twist $\mathcal S^{(1)}$ of this slice. In affine coordinates the relative Frobenius map from the slice to its twist raises each coordinate to the $p$th power. In particular, $C$ is a polynomial ring in $D$ variables.

We suppress the twist when writing matrix representatives. If $\bar\eta$ denotes the matrix representing a point of the twisted slice, we use the sign convention $X=-\bar\eta$ of \cite{I}. Thus the polynomial attached to this point is
\[
 D_X(z)=\det(zI_N-X)=\det(zI_N+\bar\eta).
\]
The nilpotent element $e$ stays fixed throughout. The matrix $X$ varies with the $p$-central character and need not be nilpotent.

\smallskip
\noindent\textbf{The full center and the Artin--Schreier map.}
Write $Z=Z(\mathcal W)$ and $\widetilde S=\Spec Z$. The inclusion $C\subset Z$ gives the restriction map $\pi\colon\widetilde S\to S$. To describe its fibers, let $\HH_s$ denote the space of monic polynomials of degree $s$. Recording the $s$ coefficients below the leading term identifies $\HH_s$ with $\A^s$. We take $\HH_0$ to consist of the constant polynomial $1$.

Put $\AS(t)=t^p-t$. For each $s$ define $a_s\colon\HH_s\to\HH_s$ by
\[
 Q(u)=\prod_{i=1}^s(u-t_i)
 \quad\longmapsto\quad
 a_s(Q)(z)=\prod_{i=1}^s\bigl(z-\AS(t_i)\bigr).
\]
Here the roots are listed with multiplicity. Each coefficient of the polynomial on the right is symmetric in $t_1,\ldots,t_s$, hence is a polynomial in the coefficients of $Q$. This proves that $a_s$ is a morphism, including at polynomials with repeated roots.

The maps $X\mapsto D_X$ and $a_N$ have the same target $\HH_N$. By the description of the full center in \cite{I}, their fiber product is
\begin{equation}\label{fiber}
 \widetilde S=S\times_{\HH_N}\HH_N
 =\{(X,Q)\in S\times\HH_N:D_X=a_N(Q)\}.
\end{equation}
More explicitly, write $D_X=z^N+c_1(X)z^{N-1}+\cdots+c_N(X)$ and $Q=u^N+q_1u^{N-1}+\cdots+q_N$. If $A_i(q_1,\ldots,q_N)$ is the coefficient of $z^{N-i}$ in $a_N(Q)$, then
\[
 Z\simeq C[q_1,\ldots,q_N]\big/
 \bigl(A_i(q_1,\ldots,q_N)-c_i\mid 1\le i\le N\bigr).
\]

\smallskip
\noindent\textbf{Normalization of the Harish--Chandra polynomial.}
We fix the normalization now because the relation $a_N(Q)=D_X$ alone does not fix the labeling of lifts. Translating a root by an element of $\F_p$ leaves its Artin--Schreier image unchanged. Write
\[
 \mathcal C_N(u)=\operatorname{cdet}
 \big(e_{ij}+\delta_{ij}(u+1-j)\big)_{1\le i,j\le N}
 \quad\text{in } U(\gl_N)[u],
\]
where the factors in each term of the determinant are multiplied in increasing column order. By \cite[(2.11)--(2.12), Lemma~4.4 and (4.14)]{GT}, its projection under $\operatorname{pr}_\chi$ is precisely the central polynomial $Q(u)$ in the shifted Yangian presentation. For the upper triangular Borel, its eigenvalue on a highest-weight vector of weight $\lambda$ is
\begin{equation}\label{capelli-weight}
 Q_\lambda(u)=\prod_{j=1}^N(u+\lambda_j+1-j),
 \qquad t_j=-\lambda_j+j-1.
\end{equation}
Indeed, in any nonidentity permutation the last moved column has row index strictly smaller than its column index. The diagonal factors to its right act by scalars, and this strictly upper triangular factor kills the vector. If $\lambda_j^p-\lambda_j=\eta(e_{jj})^p$, then $\AS(t_j)=-\eta(e_{jj})^p$, in agreement with $X=-\bar\eta$ for an upper triangular representative. We use this convention at every matrix size.
The projection $\pi(X,Q)=X$ forgets the Harish--Chandra coefficients $q_i$. Thus \eqref{fiber} describes the coordinate ring as well as the closed points.

For example, if $X$ has $N$ distinct eigenvalues, each eigenvalue $\beta$ has $p$ distinct lifts under $\AS$. Indeed, once $t^p-t=\beta$, the solutions are $t+a$ for $a\in\F_p$. Choosing one lift for each eigenvalue gives $p^N$ distinct polynomials $Q$. Now take $N=2$ and $D_X=(z-\beta)^2$. We must choose an unordered pair of lifts, with repetition allowed. There are $p$ equal pairs and $\binom p2$ distinct pairs, hence only $p(p+1)/2$ closed points in this fiber. Both matrices $X_1$ and $X_2$ of the introduction give this same list of polynomials.

\smallskip
\noindent\textbf{Ranks and Poisson brackets.}
The PBW and center theorems give free $C$-modules of ranks
\[
 \rk_C\mathcal W=p^D,\qquad \rk_C Z=p^N.
\]
In particular, every fiber of $\pi$ has a coordinate algebra of dimension $p^N$ over the residue field. In the double-root example this dimension is $p^2$, even though the fiber has only $p(p+1)/2$ distinct points. The difference is accounted for by nilpotent elements in the fiber algebra.

The algebra $\mathcal W$ is a domain. Put $K=\operatorname{Frac}C$ and $L=\operatorname{Frac}Z$. Since $Z\otimes_C K$ is a finite-dimensional domain over $K$, it is a field and equals $L$. Thus $[L:K]=p^N$. Computing the dimension of $\mathcal W\otimes_C K$ first over $K$ and then over $L$ gives
\[
 \dim_L(\mathcal W\otimes_Z L)=\frac{p^D}{p^N}=p^{D-N}=d^2.
\]
This is the source of the PI degree $d=p^{(D-N)/2}$ used in the introduction.

We next explain how the multiplication in an integral form of the Yangian determines a Poisson bracket on $Z$. Recall that a Poisson bracket is a bilinear, alternating operation satisfying the Jacobi identity and the Leibniz rule
\[
 \{a,bc\}=\{a,b\}c+b\{a,c\}.
\]
Thus each $a\in Z$ defines a derivation $H_a$ of $Z$ by $H_a(b)=\{a,b\}$. We call $H_a$ the Hamiltonian derivation associated with $a$.

\smallskip
\noindent\textit{The divided commutator.}
The commutator of two elements of $Z$ is zero in $\mathcal W$. To recover the bracket we keep track of their commutator before reduction modulo $p$. Let $R$ be the torsion-free integral form of $Y_{n,l}(\sigma)$ used in \cite[Sect.~9]{I} and put $R_p=R/pR$. Via $\phi$ we identify $R_p\otimes_{\F_p}\kk$ with $\mathcal W$. We first work over $\F_p$ and then extend the bracket $\kk$-bilinearly. This gives a bracket on all of $Z$, since taking the center commutes with extension of the ground field.

For $a,b\in Z(R_p)$ choose lifts $\widetilde a,\widetilde b\in R$. Their commutator belongs to $pR$, so there is a unique $w\in R$ with $[\widetilde a,\widetilde b]=pw$. Following \cite[Lemma~2.1]{I}, define
\begin{equation}\label{divided-bracket}
 \{a,b\}=\overline w
 =\overline{\frac{[\widetilde a,\widetilde b]}{p}},
 \qquad \overline{\phantom{x}}\colon R\longrightarrow R_p.
\end{equation}
The division takes place in $R$ before we reduce modulo $p$. For example, replacing $\widetilde a$ by $\widetilde a+pr$ changes $w$ by $[r,\widetilde b]$, whose reduction is zero because $b$ is central. The same argument applies to the second lift.

To see why $\overline w$ is central, take any $x\in R$. The commutator identity
\[
 p[w,x]=[\widetilde a,[\widetilde b,x]]
           -[\widetilde b,[\widetilde a,x]]
\]
has right-hand side in $p^2R$. Indeed, each inner commutator is divisible by $p$, and commuting its quotient with either lift gives another multiple of $p$. Thus $[w,x]\in pR$. The Leibniz rule follows from the product rule for commutators, and the Jacobi identity follows by dividing the commutator Jacobi identity for three lifts by $p^2$ before reduction. The formula is alternating even when $p=2$.

\smallskip
\noindent\textit{Restriction to the $p$-center.}
The comparison theorems of \cite[Theorems~11.1 and~11.8]{I} identify the Yangian $p$-center with $C$ and show that $\{C,C\}\subseteq C$. They also give a geometric description of this restriction. On $\mathfrak g^*$ the Lie--Poisson bracket is determined on linear functions $\lambda_y(\xi)=\xi(y)$ by
\[
 \{\lambda_y,\lambda_z\}_{\mathrm{Lie}}(\xi)=\xi([y,z])
 \qquad (y,z\in\mathfrak g).
\]
Fixing $\xi|_{\mathfrak m}=\chi|_{\mathfrak m}$ and passing to $M_e$-invariant functions on this level set gives the reduced bracket on the slice $\mathcal S$. More precisely, one extends two invariant functions to $\mathfrak g^*$, takes their Lie--Poisson bracket and restricts back to the level set. Invariance makes the result independent of the extensions. Under $C\simeq\kk[\mathcal S^{(1)}]$, the sign convention of \cite{I} gives
\[
 \{f,g\}_{C}=-\{f,g\}_{\mathrm{red}}^{(1)}
 \qquad (f,g\in C),
\]
where the superscript denotes the Frobenius twist of the reduced bracket. For instance, when $e=0$ there is no reduction, and the bracket of the twisted linear coordinates associated with $y,z$ is the negative of the coordinate associated with $[y,z]$.

The coefficients $q_i$ of $Q$ are Casimirs in $Z$ by the Harish--Chandra center calculation of \cite{I}. In general, \eqref{divided-bracket} shows immediately that an element admitting a central lift has zero bracket with every central element. Since $c_i=A_i(q_1,\ldots,q_N)$ by \eqref{fiber}, the Leibniz rule gives
\[
 \{q_i,f\}=\{c_i,f\}=0\qquad(f\in Z).
\]
In particular, fixing these coefficients imposes equations preserved by every Hamiltonian derivation.

We also use the equality of the Azumaya and smooth loci \cite{SZ,SZ26,I}. At a closed point $y\in\widetilde S$ with maximal ideal $\m_y$, this says that $\mathcal W/\m_y\mathcal W\simeq\operatorname{Mat}_d(\kk)$ exactly when $y$ is smooth.

\smallskip
\noindent\textbf{Cyclic matrices.}
Recall that $X$ is cyclic if some vector $v$ makes $v,Xv,\ldots,X^{N-1}v$ a basis of $\kk^N$. Equivalently, its minimal polynomial equals $D_X$. In Jordan form, the exponent of $z-\beta$ in the minimal polynomial is the size of the largest block for $\beta$, whereas in $D_X$ it is the sum of the sizes of all such blocks. Thus $X$ is cyclic precisely when each eigenvalue has a single Jordan block. For instance, $X_1$ in the introduction is cyclic and $X_2$ is not. The following lemma explains why this distinction matters for the smoothness of \eqref{fiber}.

\begin{lem}\label{slice}
The noncyclic locus in $S$ has codimension at least three. The map $X\mapsto D_X$ is smooth at every cyclic point. The ring $Z$ is normal.
\end{lem}
\begin{proof}
For the affine good slice the conjugation map $G\times S\to\g$, $G=GL_N$, is smooth. Indeed transversality at the distinguished point extends everywhere by the contracting Kazhdan action, as in \cite{I}. Signs and prime-field twists preserve this assertion. A noncyclic matrix has $\rk(X-\beta I)\le N-2$ for some $\beta$. For fixed $\beta$ this imposes codimension four by the matrix rank formula. Varying $\beta$ costs at most one dimension. Smooth pullback and removal of the $G$ factor give the bound. At a cyclic matrix the companion section gives surjectivity of the characteristic-polynomial differential. Its image is unchanged on the slice by transversality.
Equation \eqref{fiber} is a complete intersection by finite flatness of $a_N$ (see Section 4). Over cyclic points it is smooth by base change. The complement has codimension at least three by finiteness. Now apply Serre's criterion to the domain $Z$.
\end{proof}

\subsection{Trace conventions}
Let $B$ be a central subalgebra of $\mathcal W$ and let $T:\mathcal W\to B$ be a $B$-linear cyclic trace. For $j\ge1$, the \emph{$j$th modified discriminant ideal} of $\mathcal W$ over $B$ with respect to $T$ is the ideal of $B$ defined by
\[
 \MD_j(\mathcal{W}/B,T)=
 \left(\det(T(x_i y_k))_{i,k=1}^j:x_i,y_k\in \mathcal{W}\right).
\]
The ordinary ideal uses $y_i=x_i$. For $\mathcal{W}$ free of rank $r$ the determinant on a basis generates both top ideals at $j=r$.

\smallskip
\noindent\textbf{The trace of multiplication.}
For a finite free module $M$ over a commutative ring $R$, we write $\Tr_R(f)$ for the sum of the diagonal entries of the matrix of an $R$-linear endomorphism $f$ of $M$ in any $R$-basis. This sum is independent of the basis. In particular, each $z\in Z$ defines a $C$-linear map $m_z\colon Z\to Z$ by $m_z(w)=zw$. The \emph{trace of $Z$ over $C$} is the map
\[
 \Tr_{Z/C}\colon Z\longrightarrow C,\qquad
 \Tr_{Z/C}(z)=\Tr_C(m_z).
\]
Explicitly, if $b_1,\ldots,b_{p^N}$ is a $C$-basis of $Z$ and $zb_j=\sum_i a_{ij}b_i$ with $a_{ij}\in C$, then $\Tr_{Z/C}(z)=\sum_i a_{ii}$.

\smallskip
\noindent\textbf{The reduced trace.}
Put $L=\operatorname{Frac}Z$ and $\mathcal W_L=\mathcal W\otimes_Z L$. This is a central simple $L$-algebra of degree $d$. Choose a splitting field $F$ over $L$, that is, a field extension over which there is an isomorphism
\[
 \rho\colon\mathcal W_L\otimes_L F\xrightarrow{\ \sim\ }\operatorname{Mat}_d(F).
\]
For $u\in\mathcal W_L$, the \emph{reduced trace} is the ordinary matrix trace
\[
 \trd_{\mathcal W_L/L}(u)
 =\operatorname{tr}\bigl(\rho(u\otimes1)\bigr)
 =\sum_{i=1}^d\bigl(\rho(u\otimes1)\bigr)_{ii}.
\]
This scalar belongs to $L$ and is independent of both $F$ and $\rho$. For $u\in\mathcal W$, it belongs to $Z$. Indeed, $\mathcal W$ is finite over $Z$, so $u$ satisfies a monic polynomial over $Z$. Every eigenvalue of its matrix satisfies the same polynomial. Their sum is therefore integral over $Z$ and lies in $Z$ by normality (Lemma~\ref{slice}). We denote the resulting $Z$-linear map by $\trd\colon\mathcal W\to Z$.

\smallskip
\noindent\textbf{The two traces on $\mathcal W$.}
We use $\trd$ over the full center and the composite
\[
 \tau=\Tr_{Z/C}\circ\trd\colon\mathcal W\longrightarrow C
\]
over the $p$-center. For comparison, the regular trace of $u$ over $C$ is $\Tr_C(L_u)$, where $L_u$ acts by left multiplication on $\mathcal W$ itself. Over the splitting field, left multiplication acts on each of the $d$ columns of a matrix by the same matrix. Taking the trace down to $\operatorname{Frac}C$ therefore gives $\Tr_C(L_u)=d\,\tau(u)$. Thus the regular trace vanishes when $D>N$, since then $p$ divides $d$.

\smallskip
\noindent\textbf{Poisson orders and Poisson trace orders.}
Following Brown and Yakimov \cite[Definitions~2.1 and~2.4]{PT}, let $R$ be an affine $\kk$-algebra that is finitely generated as a module over a central subalgebra $B$. Suppose that $B$ carries a Poisson bracket $\{-,-\}$. A \emph{Poisson order} is a triple $(R,B,\partial)$ equipped with a map
\[
 \partial\colon B\longrightarrow\operatorname{Der}_{\kk}(R),
 \qquad b\longmapsto\partial_b,
\]
such that $\partial_b(c)=\{b,c\}$ for all $b,c\in B$. Thus $\partial_b$ extends the Hamiltonian derivation $\{b,-\}$ of $B$ to a derivation of $R$.

Let $T\colon R\to B$ be a $B$-linear trace map, so that $T(xy)=T(yx)$ for all $x,y\in R$. The quadruple $(R,B,\partial,T)$ is a \emph{Poisson trace order} if
\[
 T(\partial_b(x))=\{b,T(x)\}
 \qquad(b\in B,\ x\in R).
\]
In other words, applying $\partial_b$ before taking the trace gives the same result as applying the Hamiltonian derivation $\{b,-\}$ to the trace.

\smallskip
For $\mathcal W$ we have two choices of central subalgebra and trace, namely $(Z,\trd)$ and $(C,\tau)$. The following proposition shows that the same family of derivations works for both choices.

\begin{prop}\label{trace}
Equip $Z$ with the divided-commutator bracket \eqref{divided-bracket} of Section~2.1 and $C$ with its restriction as in \cite[Lemma~2.1 and Theorems~11.1, 11.8]{I}. There exists a map $\partial\colon Z\to\operatorname{Der}_{\kk}(\mathcal W)$ such that
\[
 (\mathcal W,Z,\partial,\trd)
 \qquad\text{and}\qquad
 (\mathcal W,C,\partial|_C,\tau)
\]
are Poisson trace orders. Consequently, for each $j\ge1$, the modified discriminant ideals $\MD_j(\mathcal W/Z,\trd)$ and $\MD_j(\mathcal W/C,\tau)$ are Poisson ideals of $Z$ and $C$, respectively.
\end{prop}
\begin{proof}
To extend $H_b$ from the center to $\mathcal W$, use the same integral form $R$ as in \eqref{divided-bracket}. First take $b\in Z(R_p)$ and fix a lift $\widetilde b$. For $u\in R_p$ choose any lift $\widetilde u$ and put
\[
 \partial_b(u)=\overline{[\widetilde b,\widetilde u]/p}.
\]
Centrality of $b$ makes the quotient well defined and its reduction independent of $\widetilde u$. The commutator product rule gives the derivation property. Changing $\widetilde b$ by $pr$ adds the inner derivation $[\overline r,-]$, which vanishes on the center. Choosing lifts on an $\F_p$-basis of $Z(R_p)$ and extending the resulting derivations linearly over $\kk$ gives a family on $\mathcal W$ restricting to $H_b$ on $Z$. For $b\in C$ this restriction preserves $C$ by \cite[Theorems~11.1 and~11.8]{I}.

Since $\mathcal W$ is a PI domain with normal center by Lemma~\ref{slice}, \cite[Theorem~A(2)]{PT} gives $\trd(\partial_b u)=\{b,\trd(u)\}$. To obtain the assertion for $\tau$, let $b\in C$ and write $\delta=H_b$ on $Z$. In a $C$-basis of $Z$, let $M_z$ represent multiplication by $z$ and let $P$ have as its columns the coordinates of the derivatives of the basis vectors. Applying $\delta$ to a product $zw$ gives
\[
 M_{\delta(z)}=\delta(M_z)+PM_z-M_zP,
\]
where $\delta$ acts entrywise on $M_z$. Taking matrix traces gives $\Tr_{Z/C}(\delta(z))=\delta(\Tr_{Z/C}(z))$. Composing with the reduced trace yields the required identity for $\tau$. The assertion about modified discriminant ideals now follows from \cite[Theorem~2.6]{PT}. Indeed, applying $H_b$ to a generating determinant gives a sum of determinants in which one $x_i$ or one $y_k$ is replaced by its image under $\partial_b$.
\end{proof}

\section{Poisson cores and Kac--Weisfeiler divisibility}
For a maximal ideal $\m$ of a Poisson algebra $R$ over $\kk$, its \emph{Poisson core} $\mathcal P_R(\m)$ is the largest Poisson ideal contained in $\m$ \cite[Sect.~3.2]{BG}. In the complex setting of Brown and Gordon \cite[Lemma~3.5]{BG}, the Poisson core of a point is the defining ideal of the Zariski closure of the symplectic leaf through that point.

In characteristic $p$, the identity $\{f^p,g\}=0$ gives
\[
 \m^{[p]}=(f^p\mid f\in\m)\subseteq\mathcal P_R(\m)\subseteq\m.
\]
Taking radicals yields $\sqrt{\mathcal P_R(\m)}=\m$. Thus distinct closed points always have distinct Poisson cores. To recover geometric information we retain the quotient by the core, including its nilpotent elements. Theorem~\ref{core} gives a positive-characteristic analogue of the Brown--Gordon description when the point lies on a smooth locally closed symplectic Poisson subvariety.

The key observation is that on a smooth symplectic variety the Hamiltonian vector fields locally generate all vector fields as a module over the regular functions. Hence a Poisson ideal is locally stable under all derivations. By Cartier descent \cite[Theorem~5.1]{Kat}, such an ideal is locally generated by the $p$th powers it contains. Compare also the case $n=1$ of \cite[Lemma~6]{Tik}, where Tikaradze assumes $p>2$. We give a direct proof valid also in characteristic two.

\begin{thm}\label{core}
Let $R$ be a finitely generated commutative Poisson algebra over $\kk$, and let $x$ be a closed point of $X=\Spec R$ with maximal ideal $\m_x$. Suppose that $x$ lies on a smooth locally closed Poisson subvariety $L\subseteq X$ of dimension $r$ on which the induced Poisson bracket is symplectic. Thus at each point of $L$ the bracket induces a nondegenerate alternating form on the cotangent space of $L$.

Write $I(\overline L)$ for the ideal of functions in $R$ vanishing on the reduced closure of $L$ in $X$. Then the Poisson core of $\m_x$ is
\[
 \mathcal P_R(\m_x)=I(\overline L)+\m_x^{[p]},
 \qquad \m_x^{[p]}=(f^p\mid f\in\m_x).
\]
In other words, the largest Poisson ideal contained in $\m_x$ is generated by the functions vanishing on $L$ together with the $p$th powers of functions vanishing at $x$.

More precisely, a choice of regular parameters $t_1,\ldots,t_r$ on $L$ at $x$ gives an isomorphism of $\kk$-algebras
\[
 R/\mathcal P_R(\m_x)
 \simeq \kk[t_1,\ldots,t_r]/(t_1^p,\ldots,t_r^p).
\]
Thus the core defines the first Frobenius neighborhood of $x$ in $L$. The monomials $t_1^{a_1}\cdots t_r^{a_r}$ with $0\le a_i<p$ form a basis of the quotient. In particular,
\[
 \dim_\kk\bigl(R/\mathcal P_R(\m_x)\bigr)=p^r.
\]
\end{thm}
\begin{proof}
\emph{Step 1. Construct a Poisson ideal contained in $\m_x$.}
Put $J=I(\overline L)+\m_x^{[p]}$. If $f$ vanishes on $\overline L$ and $g\in R$, then
\[
 \{f,g\}|_L=\{f|_L,g|_L\}_L=0
\]
because $L$ is a Poisson subvariety. Thus $\{f,g\}$ vanishes on the reduced closure of $L$. Also $\{f^p,g\}=0$ for every $f\in R$, so both summands of $J$ are Poisson ideals. As $x\in L$, we have
\[
 \m_x^{[p]}\subseteq J\subseteq\mathcal P_R(\m_x)\subseteq\m_x.
\]
To prove equality in the middle, it suffices to show that the quotient $A=R/J$ has no nonzero proper Poisson ideals. Indeed, $\mathcal P_R(\m_x)/J$ is a Poisson ideal of $A$ contained in the proper ideal $\m_x/J$.

\smallskip
\emph{Step 2. Compute the quotient in local coordinates.}
Since $\sqrt J=\m_x$, the algebra $A$ is a zero-dimensional Noetherian local ring. Its maximal ideal is nilpotent, so localization and completion at $x$ leave $A$ unchanged. Moreover, $L$ is open in $\overline L$ because it is locally closed. Hence the local ring of $R/I(\overline L)$ at $x$ is $\mathcal O_{L,x}$. Writing $\mathfrak n$ for its maximal ideal, we obtain
\[
 A\simeq\mathcal O_{L,x}/\mathfrak n^{[p]}
 \simeq\widehat{\mathcal O}_{L,x}/\mathfrak n^{[p]}\widehat{\mathcal O}_{L,x}.
\]
Here the image of $\m_x$ generates $\mathfrak n$, so its $p$th powers generate $\mathfrak n^{[p]}$.

By smoothness, we may choose $t_1,\ldots,t_r\in\m_x$ whose images form a basis of $\mathfrak n/\mathfrak n^2$. They are regular parameters and identify the completed local ring with $\kk[[t_1,\ldots,t_r]]$. Since $(\sum_i a_it_i)^p=\sum_i a_i^pt_i^p$, the Frobenius power of the maximal ideal is generated by $t_1^p,\ldots,t_r^p$. It follows that
\[
 A\simeq\kk[[t_1,\ldots,t_r]]/(t_1^p,\ldots,t_r^p)
 \simeq\kk[t_1,\ldots,t_r]/(t_1^p,\ldots,t_r^p).
\]
The last equality holds because only monomials with each exponent less than $p$ survive. These monomials give the asserted basis of size $p^r$.

\smallskip
\emph{Step 3. Show that Poisson ideals of $A$ are stable under partial differentiation.}
We use the bracket induced from $R$ and continue to write $t_i$ for the images of the parameters in $A$. Each partial derivative $\partial_j=\partial/\partial t_j$ is well defined on $A$, since it kills all the relations $t_i^p$. For $h\in A$ the Leibniz rule gives
\[
 \{t_i,h\}=\sum_{j=1}^r P_{ij}\partial_j h,
 \qquad P_{ij}=\{t_i,t_j\}.
\]
Modulo the maximal ideal of $A$, the matrix $P$ represents the symplectic Poisson pairing on the cotangent space of $L$ at $x$. Its determinant is therefore nonzero at $x$ and hence a unit in $A$. Multiplying by $P^{-1}$ expresses each $\partial_j h$ as an $A$-linear combination of the brackets $\{t_i,h\}$. If $h$ belongs to a Poisson ideal, all its partial derivatives belong to that ideal as well.

\smallskip
\emph{Step 4. Every nonzero Poisson ideal contains a unit.}
Let $h=\sum_\beta c_\beta t^\beta$ be a nonzero element of such an ideal, written in the basis of Step~2. Choose $\alpha$ with $c_\alpha\ne0$ and $|\alpha|$ maximal. For any other term with $c_\beta\ne0$, some $\beta_i$ must be smaller than $\alpha_i$, since otherwise $|\beta|>|\alpha|$. Consequently,
\[
 \partial_1^{\alpha_1}\cdots\partial_r^{\alpha_r}h
 =c_\alpha\prod_{i=1}^r\alpha_i!\ \in\kk^\times.
\]
Each factorial is nonzero because $\alpha_i<p$. By Step~3 the ideal contains this scalar and hence equals $A$. This proves the required equality in Step~1.
\end{proof}

We now apply Theorem~\ref{core} to the transverse slice.

The divisibility used below is the Kac--Weisfeiler divisibility already applied to the slice in \cite[Sect.~14.1]{I}. The point here is that either center recovers the same integer from its Poisson core, even where the projection between the centers is ramified.

\begin{cor}\label{core-divisibility}
Let $x\in S=\Spec C$ be a closed point represented by a matrix $X$, and let $y=(X,Q)\in\widetilde S=\Spec Z$ be any closed point above $x$ under $\pi$. Write $\m_x\subset C$ and $\m_y\subset Z$ for the corresponding maximal ideals, so $\m_y\cap C=\m_x$. Put
\[
 r=D-\dim\g^X,\qquad D=\dim\g^e,\qquad
 \g^X=\{Y\in\g\mid YX=XY\}.
\]
Then $r$ is even, and the Poisson cores in the two centers have the same colength,
\[
 \dim_\kk\bigl(C/\mathcal P_C(\m_x)\bigr)
 =\dim_\kk\bigl(Z/\mathcal P_Z(\m_y)\bigr)=p^r.
\]
In particular, the colength in $Z$ is independent of the choice of $Q$ above $x$.

For every simple $\mathcal W$-module $V$ with $p$-central character $x$, that is, with $\m_x V=0$, one has
\[
 \sqrt{\dim_\kk\bigl(C/\mathcal P_C(\m_x)\bigr)}
 =p^{r/2}\mid\dim_\kk V.
\]
Thus the same divisibility factor applies to all simple modules whose full central characters lie in $\pi^{-1}(x)$.
\end{cor}
\begin{proof}
\emph{Step 1. Find a symplectic subvariety through $x$.}
Let $G=GL_N$ and let $\mathcal O_X$ be the conjugacy orbit of $X$. In the matrix convention of Section~2.1, put $L=S\cap\mathcal O_X$. The centralizer of $X$ in $G$ is the open subset of invertible matrices in $\g^X$, so
\[
 \dim\mathcal O_X=N^2-\dim\g^X.
\]
The conjugation map $G\times S\to\g$ is smooth by the transversality used in Lemma~\ref{slice}. Its inverse image of $\mathcal O_X$ is $G\times L$, since conjugation preserves the orbit. Smooth pullback therefore gives a smooth locally closed intersection $L$ of the same codimension in $S$ as $\mathcal O_X$ in $\g$. Hence
\[
 \dim L=\dim S-\operatorname{codim}_{\g}\mathcal O_X
       =D-\dim\g^X=r.
\]

To see why the bracket restricts to $L$, recall the Hamiltonian reduction in Section~2.1. Before reduction, Hamiltonian vectors for the Lie--Poisson bracket are tangent to coadjoint orbits, which the trace pairing identifies with conjugacy orbits. A function on the slice lifts to an $M_e$-invariant function on the moment level set. For an extension to the ambient space, its Hamiltonian vector is tangent to the level set because its brackets with the moment constraints vanish there by invariance. Passing to the quotient preserves tangency to the orbit intersection, since the $M_e$-orbits themselves lie in the ambient conjugacy orbits. Thus the reduced Hamiltonian vectors are tangent to $L$.

By \cite[Sect.~14.1]{I}, the Poisson rank at a point represented by $Y\in L$ is $D-\dim\g^Y$. All such $Y$ are conjugate to $X$, so this rank is $r$ throughout $L$. The Hamiltonian vectors therefore span the tangent space of $L$ at every point. This proves that $L$ is symplectic and, in particular, that $r$ is even. Theorem~\ref{core} now gives the colength $p^r$ in $C$.

\smallskip
\emph{Step 2. Lift $L$ to the chosen full central character.}
Fix the polynomial $Q$ specifying $y$. For every $Y\in L$ we have
\[
 D_Y=D_X=a_N(Q),
\]
because conjugate matrices have the same characteristic polynomial. By \eqref{fiber}, the map $Y\mapsto(Y,Q)$ identifies $L$ with a locally closed subvariety $L_Q$ of $\widetilde S$ through $y$. Its inverse is the restriction of $\pi$.

This identification respects the Poisson brackets. Indeed, $Z$ is generated over $C$ by the coefficients $q_i$ of the universal polynomial. Restriction to $L_Q$ restricts functions in $C$ to $L$ and sends each $q_i$ to the corresponding scalar coefficient of $Q$. The first operation preserves brackets by Step~1, and the second does so because the $q_i$ are Casimirs. Thus $L_Q$ is symplectic of dimension $r$. Applying Theorem~\ref{core} to $Z$ at $y$ gives the same colength $p^r$ for every choice of $Q$.

\smallskip
\emph{Step 3. Identify the divisibility factor.}
We recall the dimension calculation in \cite[Sect.~14.1]{I}. Let $\eta$ be the ordinary $p$-character corresponding to $x$ before the Frobenius twist. The sign convention $X=-\bar\eta$ and the twist leave the centralizer dimension unchanged. Set
\[
 d_e=\frac{N^2-D}{2},\qquad
 d_\eta=\frac{N^2-\dim\g^X}{2}.
\]
Since $\m_x V=0$, the module $V$ is simple over $\mathcal W/\m_x\mathcal W$. Reduced Skryabin equivalence \cite[Theorem~9.2 and Remark~9.4]{GTM} gives
\[
 U_\eta(\mathfrak{gl}_N)
 \simeq\operatorname{Mat}_{p^{d_e}}(\mathcal W/\m_x\mathcal W).
\]
Thus the corresponding simple module for the reduced enveloping algebra has dimension $p^{d_e}\dim_\kk V$. Kac--Weisfeiler divisibility gives
\[
 p^{d_\eta}\mid p^{d_e}\dim_\kk V,\qquad
 d_\eta-d_e=\frac{D-\dim\g^X}{2}=\frac r2.
\]
Cancelling $p^{d_e}$ proves that $p^{r/2}$ divides $\dim_\kk V$. By Steps~1 and~2 this integer is the square root of either core colength.
\end{proof}

For the rectangle with $n$ rows of length $m$, $S$ is the space of monic matrix polynomials $P$ of degree $m$ with leading coefficient $I_n$. For Smith factors $q_1\mid\cdots\mid q_n$ the fixed-factor stratum of \cite{I} gives
\[
 r=mn^2-\sum_{i,j}\deg\gcd(q_i,q_j).
\]
This describes the infinitesimal structure of the core even when the rank is zero.

\section{The symmetric Artin--Schreier discriminant}
We begin with the commutative part of the trace $\tau$. Recall from \eqref{fiber} that the projection $\widetilde S\to S$ is obtained from $a_N$ by pulling back along the characteristic-polynomial map. We can therefore compute the trace discriminant of $Z$ over $C$ by first working with polynomials whose coefficients are independent variables.

For $s\ge1$ write $\Delta_s$ for the polynomial discriminant on $\HH_s$. In terms of roots $b_1,\ldots,b_s$ it is $\prod_{i<j}(b_i-b_j)^2$, with $\Delta_1=1$. We will distinguish this function from the \emph{trace discriminant} of a finite free morphism, which is the determinant of the trace pairing on its coordinate ring. The relation between the two is the content of Proposition~\ref{AS}.

\subsection*{Composing a bilinear form with a trace}
For a finite free extension $B/R$, the norm $\operatorname{Nm}_{B/R}(z)$ is the determinant of multiplication by $z$ on $B$, just as $\Tr_{B/R}(z)$ is its trace. The next lemma explains why both operations enter the computation.

\begin{lem}\label{tower}
Let $R\subset B\subset E$ be finite free extensions of commutative domains with separable extensions of fraction fields. Put $b=\rk_B E$. For the product of an $R$-basis of $B$ and a $B$-basis of $E$ one has
\[
 \operatorname{disc}(E/R)=
 \operatorname{disc}(B/R)^b
 \operatorname{Nm}_{B/R}(\operatorname{disc}(E/B)).
\]
More generally, let $M$ be a free $B$-module of rank $b$ and let $\gamma$ be a $B$-valued bilinear form on $M$ with matrix $G$ in a chosen basis. In the corresponding product basis over $R$,
\[
 \det_R(\Tr_{B/R}\circ\gamma)
 =\operatorname{disc}(B/R)^b\operatorname{Nm}_{B/R}(\det_B G).
\]
\end{lem}
\begin{proof}
The map from $M$ to its $R$-dual defined by the composite pairing factors as
\[
 M\xrightarrow{\ v\mapsto\gamma(-,v)\ }
 \operatorname{Hom}_B(M,B)
 \xrightarrow{\ \lambda\mapsto\Tr_{B/R}\circ\lambda\ }
 \operatorname{Hom}_R(M,R).
\]
Choose an $R$-basis $u_1,\ldots,u_a$ of $B$ and a $B$-basis $v_1,\ldots,v_b$ of $M$. In the middle space use the vectors $u_i v_j^*$, where $v_j^*$ is the $B$-dual basis. Evaluating their images on $u_kv_l$ gives $\delta_{jl}\Tr_{B/R}(u_i u_k)$. Thus the second map has $b$ diagonal blocks, each equal to the trace matrix of $B/R$.

The first map has matrix $G$ over $B$. To compute its determinant over $R$, extend the fraction field of $R$ to a splitting field for $\operatorname{Frac}B$. The resulting algebra is a product of $a$ copies of the splitting field. On the factor indexed by an embedding $\iota$, the matrix is $\iota(G)$. The product of their determinants is precisely $\operatorname{Nm}_{B/R}(\det_B G)$. Since $R$ embeds in the splitting field, the equality holds in $R$. Multiplying the two determinants proves the general formula. For $M=E$ and $\gamma(x,y)=\Tr_{E/B}(xy)$ the first formula follows by transitivity of trace.
\end{proof}

\subsection*{Passing from ordered roots to coefficients}
For ordered roots, each equation $t_i^p-t_i=b_i$ has derivative $-1$. Thus no degeneracy occurs in this step. To see what changes when the roots are unordered, we compute a single discriminant in two different ways.

\begin{prop}\label{AS}
For $s\ge1$ the map $a_s\colon\HH_s\to\HH_s$ is finite free of degree $p^s$ and generically \'etale. Its trace discriminant is a unit for $s=1$, and for $s\ge2$ it satisfies
\[
 \operatorname{disc}(a_s)\doteqs
 \Delta_s^{\,p^{s-1}(p-1)/2}.
\]
Here $\Delta_s$ is evaluated on the target polynomial.
\end{prop}
\begin{proof}
\emph{Step 1. Identify the two towers.}
Take algebraically independent $t_1,\ldots,t_s$ and put $b_i=t_i^p-t_i$. Write
\[
 E=\kk[t_1,\ldots,t_s],\quad U=\kk[b_1,\ldots,b_s],\quad
 B=E^{\mathfrak S_s},\quad R=U^{\mathfrak S_s}.
\]
The symmetric group permutes the indices. The elementary symmetric functions identify $R$ and $B$ with the coefficient rings of the target and source of $a_s$. Thus $R\subset B$ is the extension of interest. The two towers are $R\subset U\subset E$ and $R\subset B\subset E$.

The algebra $E$ is free over $U$ on the monomials $\prod_i t_i^{a_i}$ with $0\le a_i<p$, by successive monic division. Each equation has derivative $-1$, so this extension is \'etale. This already proves the case $s=1$.

To pass from coefficients to ordered roots, first adjoin a root of the universal monic polynomial of degree $s$. Divide by the corresponding monic linear factor and adjoin a root of the remaining polynomial of degree $s-1$. Continuing gives a tower of free extensions of ranks $s,s-1,\ldots,1$. The resulting ring is the ordered-root ring, since the original coefficients are recovered as elementary symmetric functions of the chosen roots. This proves that $U/R$ and $E/B$ are free of rank $s!$, with bases containing $1$. Both are generically separable because the generic roots are distinct.

Projection onto the coefficient of $1$ in the $B$-basis of $E$ splits $B\hookrightarrow E$ as an $R$-module map. Hence $B$ is a finite projective $R$-module, free by the Quillen--Suslin theorem since $R$ is polynomial. Comparing ranks in the two towers gives $\rk_R B=p^s$. Separability follows from that of $E/R$. This argument does not require division by $s!$ in $\kk$.

\smallskip
\emph{Step 2. Compute the discriminant of the ordered-root extension.}
We claim that $\operatorname{disc}(U/R)\doteqs\Delta_s^{s!/2}$ for $s\ge2$. The first root alone gives discriminant $\Delta_s$, since the evaluation matrix of its power basis at the $s$ roots is a Vandermonde matrix. This proves the claim for $s=2$, when the second root is already determined.

For $s\ge3$, let $R_1=R[b_1]$ and let $\Delta'$ be the discriminant of the remaining polynomial. The $s$ embeddings of $\operatorname{Frac}R_1$ over $\operatorname{Frac}R$ correspond to the possible omitted roots. A fixed factor $(b_i-b_j)^2$ occurs exactly when neither $b_i$ nor $b_j$ is omitted. Hence $\operatorname{Nm}_{R_1/R}(\Delta')=\Delta_s^{s-2}$. By induction and Lemma~\ref{tower}, the exponent of $\Delta_s$ is
\[
 (s-1)!+(s-2)\frac{(s-1)!}{2}=\frac{s!}{2}.
\]
The same computation for $E/B$ gives $\Delta(t)^{s!/2}$ up to a scalar, where $\Delta(t)=\prod_{i<j}(t_i-t_j)^2$.

\smallskip
\emph{Step 3. Compute the norm of $\Delta(t)$.}
Fix an ordering of the distinct generic roots $b_i$ and choose one lift $t_i$ of each. A point of the generic geometric fiber of $a_s$ is specified by the lifts $t_i+\alpha_i$, $\alpha_i\in\F_p$. There is no additional choice of ordering, since the image of a lift identifies its index. For each fixed pair $i<j$, every value of $\alpha_i-\alpha_j$ occurs $p^{s-1}$ times. Using $\prod_{\lambda\in\F_p}(v+\lambda)=v^p-v$, we obtain
\[
 \prod_{\alpha\in\F_p^s}(t_i-t_j+\alpha_i-\alpha_j)^2
 =\bigl((t_i-t_j)^p-(t_i-t_j)\bigr)^{2p^{s-1}}
 =(b_i-b_j)^{2p^{s-1}}.
\]
Multiplication over all pairs gives $\operatorname{Nm}_{B/R}(\Delta(t))=\Delta_s^{p^{s-1}}$.

\smallskip
\emph{Step 4. Compare the two answers.}
The trace discriminant of $E/U$ is a unit by \'etaleness. Applying Lemma~\ref{tower} first through $U$ and then through $B$ gives
\[
 \Delta_s^{p^s s!/2}\doteqs
 \operatorname{disc}(B/R)^{s!}\Delta_s^{p^{s-1}s!/2}.
\]
For each irreducible polynomial in $R$, compare its exponents on the two sides and divide the resulting integer equality by $s!$. The difference of the two displayed exponents divided by $s!$ is $p^{s-1}(p-1)/2$. This proves the formula even when $p$ divides $s!$.
\end{proof}

For example, in characteristic two write $Q(u)=u^2+au+b$. Its image has the form $z^2+cz+d$ with $c=a^2+a$ and $d=b^2+(a+1)b$. The first equation is \'etale, while the second has discriminant $(a+1)^2$. Its norm to the target is $a^2(a+1)^2=c^2$, exactly the discriminant of $z^2+cz+d$. This illustrates why the reduced equation $c=0$ and the discriminant $c^2$ must be distinguished.
\section{The discriminant over the natural \texorpdfstring{$p$}{p}-center}
Recall that $\tau$ first takes the reduced trace to $Z$ and then the trace of multiplication to $C$. Proposition~\ref{AS} computes the contribution of the second operation. We now show that along each irreducible hypersurface in $S$ the first operation gives a perfect pairing. This explains why the discriminant of the commutative extension alone determines the answer.

\begin{thm}\label{main}
Let $D=\dim\g^e$ and let $\Delta_e$ be the function on $S$ sending $X$ to $\Disc_z D_X$, where $D_X(z)=\det(zI_N-X)$. For $N\ge2$,
\[
 \operatorname{disc}(\mathcal W/C,\tau)
 \doteqs\operatorname{disc}(Z/C)^{d^2}
 \doteqs\Delta_e^{\,p^{D-1}(p-1)/2}.
\]
For $N=1$ the discriminant is a unit. In rectangular coordinates the formula uses $D_X(z)=\det P(z)$.
\end{thm}
\begin{proof}
\emph{Step 1. Compute the commutative discriminant.}
By \eqref{fiber}, $Z$ is obtained by extending the scalars of the source coefficient ring of $a_N$ along the map taking each target coefficient to the corresponding coefficient of $D_X$. Multiplication matrices in a free basis undergo the same substitution. Taking their traces and then taking a determinant commutes with this substitution. Proposition~\ref{AS} therefore gives
\[
 \operatorname{disc}(Z/C)\doteqs\Delta_e^{p^{N-1}(p-1)/2}\qquad(N\ge2).
\]
The characteristic-polynomial map is dominant since it is smooth on the nonempty cyclic locus by Lemma~\ref{slice}. Hence $\Delta_e$ is nonzero and the generic extension is separable. For $N=1$ the map is already \'etale.

\smallskip
\emph{Step 2. Work at one irreducible factor at a time.}
Although $\mathcal W$ is free over $C$, we have not assumed that it is free over $Z$. Fix a height-one prime $\mathfrak q$ of $C$ and set
\[
 R=C_{\mathfrak q},\qquad B=Z\otimes_C R,\qquad M=\mathcal W\otimes_C R.
\]
The ring $R$ is a discrete valuation ring and $B$ is finite over $R$, so $B$ has only finitely many maximal ideals. By Lemma~\ref{slice}, the noncyclic locus has codimension at least three. Thus the generic point of the divisor defined by $\mathfrak q$ is cyclic, even if it has a repeated eigenvalue. Over the cyclic locus the fiber product \eqref{fiber} is smooth, as it is smooth over the source $\HH_N$ of $a_N$. The equality of the smooth and Azumaya loci from Section~2.1 now shows that $M$ is Azumaya over $B$.

In particular $M$ is projective of constant rank $d^2$ over $B$. It is free because $B$ is semilocal. Indeed, choose $d^2$ elements giving bases modulo all maximal ideals simultaneously by the Chinese remainder theorem. They give a basis after localization at each maximal ideal and hence over $B$.

\smallskip
\emph{Step 3. Examine the reduced-trace pairing.}
After a faithfully flat \'etale extension splitting $M$, the pairing becomes $(A,A')\mapsto\operatorname{tr}(AA')$ on $d\times d$ matrices. For matrix units one has
\[
 \operatorname{tr}(e_{ij}e_{kl})=\delta_{jk}\delta_{il}.
\]
Thus $e_{ij}$ is dual to $e_{ji}$. The Gram determinant is a unit after the extension and hence a unit in $B$. This argument remains valid if $\operatorname{tr}(I_d)=0$ in $\kk$.

Apply the bilinear form part of Lemma~\ref{tower} to $M$ over $B$. The norm of the Gram determinant just computed is a unit in $R$. Changing from a product basis to the localization of our original $C$-basis also changes the determinant by a unit. Consequently
\[
 v_{\mathfrak q}\bigl(\operatorname{disc}(\mathcal W/C,\tau)\bigr)
 =d^2 v_{\mathfrak q}\bigl(\operatorname{disc}(Z/C)\bigr).
\]
This holds for every height-one prime. Unique factorization in $C$ gives equality up to a scalar. Finally $d^2=p^{D-N}$, so $d^2p^{N-1}=p^{D-1}$. The rectangular identity follows from the block companion description in \cite[Sect.~13]{I}.
\end{proof}

\subsection*{The reduced equation of the divisor}
The discriminant formula describes multiplicities. To identify its prime factors we must also show that the repeated-root locus stays irreducible on the slice. Dominance of the characteristic-polynomial map alone would not imply this.

\begin{prop}\label{prime}
For $N\ge2$ the repeated-root locus on $S$ is an irreducible hypersurface. Its reduced equation $f_e$ generates a Poisson prime ideal of $C$. For odd $p$ one may take $f_e=\Delta_e$. For $p=2$ the Vandermonde product is symmetric in the roots, and evaluating it on $D_X$ gives $f_e$ with $\Delta_e=f_e^2$.
\end{prop}
\begin{proof}
\emph{Step 1. Mark a repeated root.}
Consider the scheme
\[
 T=\{(X,\beta,R)\in S\times\A^1\times\HH_{N-2}:
                   D_X(z)=(z-\beta)^2R(z)\}.
\]
The projection to $S$ is finite. Indeed, $\beta$ satisfies the monic equation $D_X(\beta)=0$, and division by the monic polynomial $(z-\beta)^2$ expresses the coefficients of $R$ in terms of $X$ and $\beta$. Its image is precisely the repeated-root locus. For $N=2$ the residual polynomial is $1$.

The ambient space has dimension $D+N-1$, and comparison of coefficients gives $N$ equations. Every component of $T$ therefore has dimension at least $D-1$. Finiteness and the nonvanishing of $\Delta_e$ give the reverse inequality. Thus $T$ is a complete intersection of pure dimension $D-1$ and in particular is Cohen--Macaulay.

\smallskip
\emph{Step 2. Prove normality and irreducibility.}
The scheme $T$ is the pullback of $S\to\HH_N$ along $(\beta,R)\mapsto(z-\beta)^2R$. Above the cyclic locus the projection of $T$ to $\A^1\times\HH_{N-2}$ is smooth by base change. This parameter space is smooth over $\kk$, so $T$ is smooth there. The complement has dimension at most $D-3$ by finiteness and Lemma~\ref{slice}. Hence $T$ is regular in codimension one and satisfies Serre's condition $S_2$. Serre's criterion gives normality.

We use the contracting action on the good slice from Section~2.1. In matrix coordinates the action is a scalar dilation followed by conjugation. If the scalar is $\lambda$ (a positive power of the action parameter), every root scales by $\lambda$. Thus the action lifts to $T$ by
\[
 \beta\longmapsto\lambda\beta,\qquad
 R(z)\longmapsto\lambda^{N-2}R(z/\lambda).
\]
The coefficient of degree $N-2-i$ is multiplied by $\lambda^i$, so the limit exists at zero. Every point tends to the same triple consisting of the distinguished nilpotent, $0$ and $z^{N-2}$. Each irreducible component is preserved by the connected acting torus and contains this limit. Distinct components of a normal scheme are disjoint. Hence there is only one component, and its finite image in $S$ is irreducible.

\smallskip
\emph{Step 3. Determine the multiplicity of the polynomial discriminant.}
In the ordered-root ring every factor of $\Delta_N$ is a product of root differences up to a scalar. A symmetric factor must have the same exponent on every unordered pair, since the symmetric group acts transitively on pairs. The product with exponent one changes sign under a transposition. It is therefore symmetric exactly in characteristic two. This proves that the reduced equation in coefficient space is $\Delta_N$ for odd $p$ and its Vandermonde square root for $p=2$.

Pull this reduced equation back to $S$. Over cyclic points the pullback of the reduced hypersurface is reduced by smoothness. The generic point of the unique divisor is cyclic, since the noncyclic locus has codimension at least three. In the factorial ring $C$ the pulled-back equation thus has one prime factor and that factor has exponent one. Finally $f_e$ is a polynomial in the Casimirs $c_i$ of Section~2.1, so $(f_e)$ is stable under all Hamiltonian derivations.
\end{proof}

In particular, when $p=2$ the order of the trace discriminant along $(f_e)$ is $2^{D-1}$. The factor of two comes from $\Delta_e=f_e^2$. In all characteristics the reduced equation detects only the coincidence of eigenvalues. The next section examines which points above this divisor support smaller simple modules.
\section{Full-center discriminants and Poisson prime ideals}
We now use the reduced trace with values in $Z$. Write
\[
 \mathfrak D=\MD_{d^2}(\mathcal W/Z,\trd).
\]
At an Azumaya point the fiber is a matrix algebra and the pairing has rank $d^2$. By \cite[Main Theorem (a),(b)]{BY}, the zero set of $\mathfrak D$ is exactly the non-Azumaya locus. The same holds for the ordinary top discriminant ideal. We will describe this common zero set and its irreducible components. This determines the radical of $\mathfrak D$. The multiplicities in the ideal itself require additional information, as we will see in Sections~9, 11 and~12.

\subsection*{Two conditions on one eigenvalue}
Fix a closed point $(X,Q)$ of \eqref{fiber}. For each eigenvalue $\beta$ of $X$ let $M_\beta$ be its multiplicity in $D_X$ and let $s_\beta$ be the size of its largest Jordan block. For each $t$ satisfying $\AS(t)=\beta$, let $n_t$ be the multiplicity of $t$ in $Q$, with $n_t=0$ if $Q(t)\ne0$. The equation $a_N(Q)=D_X$ gives
\[
 \sum_{\AS(t)=\beta}n_t=M_\beta,\qquad
 R_\beta:=\max_{\AS(t)=\beta}n_t\le M_\beta.
\]
Let $m_X$ be the minimal polynomial of $X$. The two polynomials
\[
 D_X/m_X=\prod_\beta(z-\beta)^{M_\beta-s_\beta},
 \qquad h_Q=\prod_\beta(z-\beta)^{M_\beta-R_\beta}
\]
measure different failures of uniqueness. The first has a root at $\beta$ if there is more than one Jordan block for $\beta$. The second has a root there if the multiplicity $M_\beta$ is distributed among at least two different lifts. The smoothness criterion of \cite[Sect.~14]{I} and the equality of the smooth and Azumaya loci give
\begin{equation}\label{bad}
 V(\mathfrak D)=
 \{(X,Q):\gcd(D_X/m_X,h_Q)\ne1\}.
\end{equation}
We call a common root in \eqref{bad} a \emph{bad eigenvalue} for the pair $(X,Q)$. For example, if the only repeated eigenvalue has multiplicity two, a single block of size two makes the first exponent zero. Two blocks of size one make that exponent one, and the second exponent is then one precisely for distinct lifts.

For comparison, Krylyuk \cite[Theorem~2]{Kry} describes singular points for classical semisimple Lie algebras when the characteristic does not divide the order of the Weyl group. In the overlapping type $A$ case with $e=0$ and $p>N$, the derived factor for an eigenvalue of multiplicity $M_\beta$ is of type $A_{M_\beta-1}$ when $M_\beta>1$. A shifted weight restricts to zero on its trace-zero diagonal precisely when the entries there are all equal. The nilpotent part in that factor is nonregular precisely when it has more than one block. Passing from $\mathfrak{sl}_N$ to $\gl_N$ adds a central torus in this range. These are the two tests above. We use the all-characteristic slice criterion of \cite{I} and now separate the locus into its irreducible components by the differences between lifts.

\subsection{Marking an eigenvalue}
Assume that $e$ has at least two Jordan blocks. We first keep track of an eigenvalue satisfying the Jordan block condition. Let $B_2$ be the closed subscheme defined by the $(N-1)$-minors of $X-\beta I_N$. Its points are
\[
 B_2=\{(X,\beta)\in S\times\A^1:\rk(X-\beta I_N)\le N-2\}.
\]
The kernel has dimension at least two. In particular $(z-\beta)^2$ divides $D_X(z)$. This divisibility holds over the coordinate ring as well, since the constant and linear terms of $\det((X-\beta I_N)-vI_N)$ are, up to signs, the determinant and a sum of $(N-1)$-minors. Thus monic division gives a regular map
\[
 (X,\beta)\longmapsto R_{X,\beta}(z)=D_X(z)/(z-\beta)^2\in\HH_{N-2}.
\]
We next choose one lift $t$ of $\beta$ and a polynomial accounting for the remaining $N-2$ roots. Set
\[
 L_2=\{(X,\beta,t,Q')\in B_2\times\A^1\times\HH_{N-2}:
       \AS(t)=\beta,\ a_{N-2}(Q')=R_{X,\beta}\}.
\]
For $a\in\F_p^\times$, the second lift $t+a$ is distinct from $t$ and has the same Artin--Schreier image. Denote by $\cD_a$ the image of
\begin{equation}\label{map}
 L_2\longrightarrow\widetilde S,\qquad
 (X,\beta,t,Q')\longmapsto (X,(u-t)(u-t-a)Q').
\end{equation}
The image lies in $\widetilde S$ because the two new factors together contribute $(z-\beta)^2$ to $a_N(Q)$. The parameter $a$ enters only in the map, so one incidence scheme $L_2$ suffices for all the components.

\begin{lem}\label{marked}
The scheme $B_2$ is normal and irreducible of dimension $D-3$. The scheme $L_2$ is integral of the same dimension.
\end{lem}
\begin{proof}
\emph{Step 1. Compute the dimension of $B_2$.}
First allow the matrix to vary in all of $\g$. The change of variables $(Y,\beta)\mapsto(Y-\beta I_N,\beta)$ identifies the ambient incidence scheme with the product of $\A^1$ and the space of matrices of rank at most $N-2$. The latter is normal of codimension $(N-(N-2))^2=4$ by the generic determinantal variety theorem \cite{BV}.

Pull back by the smooth map
\[
 G\times S\times\A^1\longrightarrow\g\times\A^1,\qquad
 (g,X,\beta)\longmapsto(gXg^{-1},\beta).
\]
The inverse image is $G\times B_2$ because the rank condition is invariant under conjugation. Smooth pullback preserves normality and codimension here, and removing the smooth factor $G$ gives normality of $B_2$ and dimension $(D+1)-4=D-3$. The distinguished nilpotent has at least two blocks, so together with $\beta=0$ it belongs to $B_2$. The contracting action of Proposition~\ref{prime} preserves the rank condition when $\beta$ scales with $X$. All components contain this distinguished point, and normality again forces irreducibility.

\smallskip
\emph{Step 2. Construct a family with independently varying eigenvalues.}
Let $U\subseteq B_2$ be the open subset where $R_{X,\beta}$ has distinct roots, all different from $\beta$. We will use a family over the open subset of affine space with coordinates
$\beta,b_1,\ldots,b_{N-2}$ on which these $N-1$ values are pairwise distinct. The family has one copy of $\beta$ in each of two different Jordan chains and the remaining roots $b_i$ assigned to the remaining positions in any fixed order.

Here is the construction in the moment level set of Section~2.1. On a row of length $k$ with prescribed characteristic polynomial $z^k+d_1z^{k-1}+\cdots+d_k$, take the companion matrix with ones on the superdiagonal and last row $(-d_k,-d_{k-1},\ldots,-d_1)$. In the convention $X=-\bar\eta$ use the negatives of the prescribed roots for the matrix before negation. We work throughout in the twisted matrix coordinates. The coefficients are polynomial in the chosen roots, including when $k=1$.

The direct sum of these blocks differs from the distinguished nilpotent only in the last row of each chain. Each added matrix unit has degree at most zero, since its target is the rightmost box of that row. It pairs to zero under the trace form with every negative-degree matrix unit. Thus the direct sum belongs to the required moment level $\chi+\mathfrak m^\perp$. The product decomposition of this level as $M_e\times\mathcal S$ in \cite{GTM,I}, with the same construction after twisting, projects the family regularly to the slice. This projection preserves conjugacy. In particular the two separate blocks give two independent eigenvectors for $\beta$ and the residual polynomial is $\prod_i(z-b_i)$. We have obtained a morphism into $U$, proving in particular that $U$ is nonempty. For $N=2$ the residual polynomial is $1$ and only $\beta$ varies.

\smallskip
\emph{Step 3. Prove connectedness over $U$.}
Write $L_2|_U$ for the inverse image of $U$. It is finite \'etale over $U$. Indeed, the first lift satisfies an equation of derivative $-1$, and the other lifts are obtained from $a_{N-2}$ over the distinct-root locus, where the trace discriminant is a unit by Proposition~\ref{AS}. We use the identity map of a point when $N=2$.

Pull the cover back to the family of Step~2. Since the $b_i$ are distinct, a residual polynomial $Q'$ determines exactly one lift $v_i$ of each $b_i$. This labeling is regular. In the algebra with defining polynomial $Q'$, the pairwise coprime factors $\AS(u)-b_i$ give a decomposition by the Chinese remainder theorem. On each rank-one summand multiplication by $u$ is the scalar $v_i$. Conversely $Q'=\prod_i(u-v_i)$. The pullback is therefore given by
\[
 t^p-t=\beta,\qquad v_i^p-v_i=b_i\quad(1\le i\le N-2).
\]
Eliminating the parameters on the right leaves a nonempty open subset of affine space with coordinates $t,v_1,\ldots,v_{N-2}$. In particular the pullback is connected.

Every connected component of a finite \'etale cover of the connected base $U$ maps onto $U$, since its image is both open and closed. If the cover had more than one component, each would have nonempty inverse image in the family, contradicting connectedness of the pullback. Thus $L_2|_U$ is connected. It is normal by \'etaleness over a normal scheme, hence integral.

\smallskip
\emph{Step 4. Pass from $U$ to $B_2$.}
The map $L_2\to B_2$ is finite free of rank $p\cdot p^{N-2}=p^{N-1}$ by base change from the two root equations. In particular $\kk[L_2]$ is torsion-free over the domain $\kk[B_2]$. It embeds into its localization over the fraction field of $\kk[B_2]$, which is a domain by Step~3. Thus $\kk[L_2]$ is a domain even along the repeated-root locus of $R_{X,\beta}$. Finiteness and surjectivity give the dimension assertion.
\end{proof}

\begin{thm}\label{components}
If $e$ has at least two Jordan blocks, then
\[
 \sqrt{\mathfrak D}=\bigcap_{a\in\F_p^\times/\{\pm1\}} I(\cD_a)
\]
is an irredundant intersection of height-three Poisson prime ideals of $Z$. There are $(p-1)/2$ components for odd $p$ and one for $p=2$. If $e$ is regular nilpotent, then $\mathfrak D=Z$.
\end{thm}
\begin{proof}
\emph{Step 1. The images are closed and have codimension three.}
In \eqref{map}, $t$ is integral over the target coordinate ring because $Q(t)=0$. Once $t$ is adjoined, $\beta=t^p-t$ is known and the coefficients of $Q'$ are recovered by monic division by $(u-t)(u-t-a)$. Hence the map is finite. By Lemma~\ref{marked} its image is closed and irreducible of dimension $D-3$. Since $\dim\widetilde S=\dim S=D$, its vanishing ideal is prime of height three.

\smallskip
\emph{Step 2. Identify the union and separate its members.}
Every point in the image has the two properties in \eqref{bad}. Conversely, given a bad eigenvalue, choose distinct lifts $t,t'$ occurring in $Q$. Then $a=t'-t$ satisfies $a^p-a=0$ and $a\ne0$. Dividing out the chosen factors produces $Q'$ and hence a preimage in $L_2$. The Nullstellensatz gives the asserted radical equality.

Interchanging $t$ and $t'$ changes $a$ to $-a$ and leaves $Q$ unchanged. Over the open set $U$ constructed in the proof of Lemma~\ref{marked}, only $\beta$ is repeated, with multiplicity exactly two. Its lifts therefore determine a unique unordered pair and hence a unique sign class. Each image contains such points, proving irredundancy and the asserted count.

\smallskip
\emph{Step 3. Check Poisson stability directly.}
Let $y=(X,Q)\in\cD_a$. The subvariety $L_Q$ in the proof of Corollary~\ref{core-divisibility} keeps $Q$ fixed while $X$ varies in its orbit intersection with the slice. The Jordan block sizes and the chosen pair of lifts are constant along $L_Q$, so $L_Q\subseteq\cD_a$. For $f\in I(\cD_a)$ and $g\in Z$, restriction to this Poisson subvariety gives
\[
 \{g,f\}(y)=\{g|_{L_Q},f|_{L_Q}\}_{L_Q}(y)=0.
\]
This holds at every closed point of $\cD_a$, so $\{g,f\}\in I(\cD_a)$. The direct argument is important in characteristic $p$. For example, in $\kk[x,y]$ with $\{x,y\}=1$, the ideal $(x^p)$ is Poisson but its radical $(x)$ is not.

Finally, if $e$ is regular nilpotent, $D=N$ and $d=1$. The generic central simple algebra is its center. Since $\mathcal W$ embeds in this algebra, it is commutative and equals $Z$. The reduced trace is the identity, and the size-one determinant obtained from $1,1$ is a unit.
\end{proof}
\section{Rank-two Yangians and recursive prime decomposition}
For the rectangular pyramid with two rows of length $m\ge1$, the algebra is $Y_2^{(m)}$, and $N=2m$, $D=4m$, $d=p^m$. We now give equations for the component maps using the matrix coordinates of \cite[Sects.~8 and~13]{I}. A point of the full central spectrum $\widetilde S_m$ is a pair
\[
 P(z)=z^m I_2+P_1z^{m-1}+\cdots+P_m,\qquad
 Q\in\HH_{2m},\qquad \det P(z)=a_{2m}(Q)(z).
\]
Take $\widetilde S_0$ to be the single pair $(I_2,1)$. The recursion below removes one column of the rectangle. The two boxes removed account for the two linear factors removed from $Q$.

\subsection*{Reading the Jordan condition from the matrix polynomial}
For a rectangle with $n$ rows, the block companion matrix represents multiplication by $z$ on $\kk[z]^n/P(z)\kk[z]^n$. If $q_1\mid\cdots\mid q_n$ are the monic Smith factors, this module is the direct sum of the cyclic modules $\kk[z]/(q_i)$. Its characteristic polynomial is $\prod_i q_i$, and its minimal polynomial is their least common multiple $q_n$. Thus
\[
 D_X/m_X=q_1\cdots q_{n-1}.
\]
Here $q_i$ denote Smith factors, distinct from the scalar coefficients of $Q$ used in Section~2.1. When $n=2$, $q_1$ is the monic greatest common divisor of the four entries of $P$. Consequently $\beta$ satisfies the Jordan condition of Section~6 exactly when $P(\beta)$ is the zero matrix. Vanishing of $\det P(\beta)$ alone only says that $\beta$ is an eigenvalue. The separate condition on the lifts must still be checked in $Q$.

\begin{prop}
For $a\in\F_p^\times$, the component $\cD_a$ at level $m$ is the image of the finite morphism
\[
 \begin{aligned}
 \Phi_a\colon\widetilde S_{m-1}\times\A^1&\longrightarrow\widetilde S_m,\\
 (P',Q',t)&\longmapsto
 \big((z-\AS(t))P',(u-t)(u-t-a)Q'\big).
 \end{aligned}
\]
Its defining ideal is $\ker\Phi_a^*$, where $\Phi_a^*$ is the pullback homomorphism induced by $\Phi_a$. With the product Poisson structure on the source, in which $t$ is a Casimir, $\Phi_a$ is Poisson.
\end{prop}
\begin{proof}
\emph{Step 1. Check the equation and recover the parameters.}
Write $\beta=\AS(t)=\AS(t+a)$. Multiplying a $2\times2$ matrix polynomial by $z-\beta$ multiplies its determinant by $(z-\beta)^2$. On the other hand,
\[
 a_{2m}\big((u-t)(u-t-a)Q'\big)
   =(z-\beta)^2a_{2m-2}(Q').
\]
The two sides therefore agree whenever $\det P'=a_{2m-2}(Q')$. Moreover, the new matrix vanishes at $\beta$ and the new polynomial has the required pair of lifts. Thus the image lies in $\cD_a$.

Conversely take $(P,Q)\in\cD_a$ and choose the order of the two marked roots so they are $t,t+a$. Each entry of $P$ is divisible by $z-\beta$, so $P'=P/(z-\beta)$ is monic of degree $m-1$ with leading coefficient $I_2$. Divide $Q$ by the two chosen factors. Cancelling $(z-\beta)^2$ in the determinant identity shows that the resulting pair lies in $\widetilde S_{m-1}$.

\smallskip
\emph{Step 2. Prove finiteness and identify the ideal.}
The coordinate $t$ satisfies the monic equation $Q(t)=0$. Monic division expresses every coefficient of $P'$ and $Q'$ in terms of $t$ and the target coordinates. Hence the coordinate ring of the source is finite over the image of $\Phi_a^*$. It is a domain, so the kernel is prime. A function belongs to the kernel precisely when it vanishes on all the parametrized pairs, proving the claim.

\smallskip
\emph{Step 3. Check the bracket on generators.}
The matrix coefficients satisfy the polynomial form of the rational bracket from \cite[Sect.~8]{I},
\[
 (z-w)\{P_{ij}(z),P_{kl}(w)\}
 =P_{kj}(w)P_{il}(z)-P_{kj}(z)P_{il}(w).
\]
Under $\Phi_a^*$ each entry acquires the scalar factor $z-\beta$ or $w-\beta$. Since $\beta$ is Poisson central, the Leibniz rule multiplies the left side by $(z-\beta)(w-\beta)$, the same factor as on the right. The pullbacks of the coefficients of $Q$ are polynomials in $t$ and the coefficients of $Q'$, all Casimirs. This proves compatibility for every pair of generators.
\end{proof}

At a general point of $\cD_a$, the only repeated eigenvalue is $\beta$ and its two lifts are distinct. If $p$ is odd, precisely one ordering gives the specified difference $a$, so $t$ and both quotients are recovered uniquely. When $p=2$, the two choices $t$ and $t+1$ have the same difference and give the same image.

For $m=1$ the parametrization reduces to
\[
 P(z)=(z-\AS(t))I_2,\qquad Q(u)=(u-t)(u-t-a).
\]
This recovers the scalar matrix $X_2$ of the introduction. At $m=2$ one starts with $P'(z)=zI_2-X'$ and obtains
\[
 P(z)=z^2I_2-z(X'+\beta I_2)+\beta X'.
\]
Here $Q'$ may be any monic quadratic with $a_2(Q')=\det(zI_2-X')$. This gives an explicit way to generate all points of a component at the next level. The kernel description determines the prime ideal of each component. To determine the orders of vanishing of trace minors we need the specialized pairing itself.

\section{Modified discriminant ideals for arbitrary pyramids}
We return to an arbitrary pyramid. Recall that $D=\dim\gl_N^e$ and $d=p^{(D-N)/2}$. Set $J_j=\MD_j(\W/Z,\trd)$, $J_0=Z$ and $J_j=0$ for $j>d^2$. For a matrix $G$ write $I_j(G)$ for its ideal of $j$-minors. The construction below gives generators directly from the action of the center. Its matrix has size $p^D$, so a separate local analysis will be useful for decompositions.

\subsection{A single matrix for all the ideals}
Use the center presentation of Section~2.1, with the Harish--Chandra coordinates induced from $U(\gl_N)$ as in \cite{SZ26}. Put
\[
 Q(u)=u^N+q_1u^{N-1}+\cdots+q_N,\qquad
 D_X(z)=z^N+c_1z^{N-1}+\cdots+c_N.
\]
If $t_i$ are the roots of $Q$, let $A_i(q)$ be the coefficient of $z^{N-i}$ in $\prod_k(z-t_k^p+t_k)$. Thus
\[
 Z=C[q_1,\ldots,q_N]/(A_i(q)-c_i:1\le i\le N).
\]
We use the same letters for the residue classes. Choose a $C$-basis $w_1,\ldots,w_M$ of $\W$, where $M=p^D$. Let $L_i\in\Mat_M(C)$ represent multiplication by $q_i$ on this basis. They commute. For tuples of indeterminates $v,w$ define
\[
 B_{ij}(v,w)=
 \frac{A_i(w_1,\ldots,w_{j-1},v_j,\ldots,v_N)
       -A_i(w_1,\ldots,w_j,v_{j+1},\ldots,v_N)}{v_j-w_j}.
\]
In this formula alone the $w_i$ are indeterminates. The quotient is polynomial, so the following evaluation involves no division by matrices. Put
\[
 \mathcal B(v,w)=\det\nolimits_N(B_{ij}(v,w)),\qquad
 \mathcal M=\mathcal B((q_i I_M)_i,(L_i)_i)\in\Mat_M(Z).
\]
We first take the determinant in the polynomial ring and then evaluate. Denote by $I_j(H)$ the ideal of size-$j$ minors of a matrix $H$.

The determinant $\mathcal B$ is the multivariate B\'ezoutian for the equations $A_i-c_i$. Its role in recovering a dual basis is the diagonal construction of Scheja and Storch, discussed for example in \cite{BMP}. We give the relative calculation over $C$ below. The key step for the modified discriminants is to evaluate the second set of variables on the central multiplication operators of $\W$.

\begin{thm}\label{global}
For every pyramid and every $j\ge1$,
\[
 \boxed{\ J_j=I_j(\mathcal M).\ }
\]
More precisely, the trace matrix on the chosen $C$-basis is obtained from $\mathcal M$ by an invertible row operation over $C$. In particular the formula works after localization at any intersection of the components of Theorem~\ref{components}.
\end{thm}
\begin{proof}
\emph{Step 1. A perfect functional for $Z/C$.}
Give $q_i$ weight $i$ and the elements of $C$ weight zero. The leading part of $A_i$ is $q_i^p$, since replacing any $t_k^p$ by $t_k$ lowers the weight. Thus the monomials $q^\alpha$, $0\le\alpha_i<p$, span by reduction of powers. They form a basis by the rank $p^N$ of $Z/C$. In particular the associated graded algebra for this filtration is $C[q]/(q_i^p)_i$. Put $\omega=(p-1,\ldots,p-1)$ and let $\lambda:Z\to C$ extract the coefficient of $q^\omega$ in this basis. The form $\lambda(ab)$ is perfect. Indeed, pair $q^\alpha$ with $q^{\omega-\beta}$ and order by increasing weight of $\alpha,\beta$. Entries of weight below the top vanish, and on equal-weight blocks the associated graded calculation gives the identity. Thus the matrix is triangular with diagonal one.

\emph{Step 2. Reconstruct an element of $Z$ from its $\lambda$-pairings.}
In $Z\otimes_C Z$ set $v_i=q_i\otimes1$ and $w_i=1\otimes q_i$. The telescoping identity $B(v,w)(v-w)=A(v)-A(w)=0$ and the adjugate identity give
\[
 (v_i-w_i)\mathcal B(v,w)=0\quad\text{for all }i.
\]
The determinant has total weight at most $(p-1)\sum_i i$. Its highest part is
$\prod_i\sum_{k=0}^{p-1} v_i^{p-1-k}w_i^k$.
Indeed, entry $(i,j)$ has weight at most $pi-j$ and only diagonal entries attain the bound. Since power reduction strictly lowers weight, the coefficient of $w^\omega$ is exactly one. Therefore
\[
 (1\otimes\lambda)\big(\mathcal B(v,w)(1\otimes z)\big)=z
 \quad(z\in Z).
\]
Here the factor $z$ can be moved to the first tensor factor by the annihilation identity.

\emph{Step 3. The reduced trace identifies $\W$ with its $Z$-dual.}
The $Z$-module $\W$ is reflexive. In detail, at a prime of $Z$ the parameters of the contracted regular local ring of $C$ form a regular sequence on the localized module by $C$-freeness and localization. Heights agree by finite flatness. Thus the module satisfies $S_2$, and it is torsion-free. Over the normal domain $Z$ its dual is reflexive as well. The trace pairing gives a map
\[
 \W\longrightarrow\Hom_Z(\W,Z),\qquad v\longmapsto (u\mapsto\trd(uv)).
\]
It is an isomorphism at every height-one prime by the Azumaya property and the matrix-unit pairing. Reflexivity extends this isomorphism across the remaining locus. This is an isomorphism of modules. It does not assert local freeness at singular points.

By Step~1 and adjunction, postcomposition with $\lambda$ identifies $\Hom_Z(\W,Z)$ with $\Hom_C(\W,C)$. Explicitly, a $C$-linear map $f$ determines the unique element of $Z$ pairing against any $z\in Z$ to give $f(zu)$ for each $u$. Thus the matrix $H=(\lambda(\trd(w_iw_j)))_{ij}$ lies in $\GL_M(C)$.

\emph{Step 4. Compute the matrix.}
Write $\mathcal B(v,w)=\sum_\nu a_\nu\otimes b_\nu$ in $Z\otimes_C Z$. Then $\mathcal M=\sum_\nu a_\nu L_{b_\nu}$, where $L_b$ represents multiplication by $b$. Step~2 gives
\[
 (H\mathcal M)_{ij}
 =\sum_\nu a_\nu\lambda\big(b_\nu\trd(w_iw_j)\big)
 =\trd(w_iw_j).
\]
The $C$-basis generates over $Z$, so multilinearity identifies the minors on this list with $J_j$. Invertibility of $H$ proves the theorem.
\end{proof}

The functional $\lambda$ in this proof is distinct from the multiplication trace $\operatorname{Tr}_{Z/C}$. Replacing it by the latter would destroy perfectness precisely along the discriminant of Section~5. The matrix $\mathcal M$ also satisfies
\[
 \mathcal M(q_i I_M-L_i)=0,\qquad
 \mathcal M^2=\det\big(\partial A_i/\partial q_j\big)\mathcal M.
\]
The second identity follows by substituting $w=v$ in one factor of the square using the first identity. These are useful checks on an implementation even at ramified points.

\subsection*{What the rank counts at an arbitrary point}
Fix $y=(X,Q)$ over $x$ and let $A_y$ be the local factor at $y$ of the finite algebra $Z/\m_x Z$. Write $M_y$ for the corresponding factor of $\W/\m_x\W$, before reduction by $\m_y$. Let $\operatorname{frk}_A M$ denote the largest number of copies of $A$ that split off $M$ as a direct summand.

For enveloping algebras, the description of the central fiber as a product of local algebras goes back to Mirkovi\'c and Rumynin \cite[Theorem~10]{MR}. Brown and Gordon \cite[Sect.~3.8]{BGram} explain this description and show that the local factors are Frobenius algebras under their hypotheses. Here we use the action of the socle of $A_y$ on $M_y$ to compute the rank of the reduced-trace pairing. We give the argument directly for every prime $p$.
\begin{cor}\label{free}
The rank of the specialized reduced-trace pairing at $y$ is
\[
 \operatorname{frk}_{A_y} M_y=\dim_\kk(\operatorname{soc}(A_y)M_y).
\]
Consequently $y\in V(J_j)$ exactly when this free rank is less than $j$.
\end{cor}
\begin{proof}
After specializing the first factor of $\mathcal B$ at $y$, the resulting element $b_y$ of $Z/\m_xZ$ is annihilated by all $q_i-q_i(y)$ and has $\lambda$-value one. It vanishes on all other local factors and spans the socle of $A_y$. Indeed Step~1 gives a perfect associative pairing on the fiber and on each local factor, so the annihilator of the maximal ideal there is dual to its one-dimensional residue field. Theorem~\ref{global} computes the rank as $\dim_\kk b_yM_y$.

For completeness, if $b_y v\ne0$, the map $A_y\to M_y$ sending $1$ to $v$ is injective, since every nonzero ideal meets the socle. It splits because $A_y\simeq\Hom_\kk(A_y,\kk)$ is injective over itself. Splitting off copies until $b_y$ kills the remainder proves the assertion.
\end{proof}
For example, if the local factor is $\kk[\epsilon]/(\epsilon^2)$, the rank is the number of size-two Jordan blocks of multiplication by $\epsilon$ on $M_y$. A size-one block contributes zero. For a $p$-central point this computation uses only the Harish--Chandra action on the restricted algebra.

This distinguishes two quotients which are easy to confuse. The module used in the free-rank calculation still sees the nilpotents in the center fiber. Passing immediately to $\W/\m_y\W$ discards that information.

The choice of trace also matters. Corollary~\ref{free} concerns $\trd$ at a single point $y$ of the full center. For $\tau=\Tr_{Z/C}\circ\trd$ at $x$, the contribution of $M_y$ to the pairing is multiplied by $\dim_\kk A_y$ viewed in $\kk$. Indeed, multiplication by $a\in A_y$ is the sum of the scalar operator $a(y)I$ and a nilpotent operator, so its trace is $(\dim_\kk A_y)a(y)$. Thus if $p$ divides $\dim_\kk A_y$, this entire factor contributes zero to the pairing over the $p$-center.

\subsection{Evaluation ideals and direct sums}
By multilinearity one can use any finite generating list in either variable of the pairing, as in \cite[Lemma 1.11(1)]{CPWZ}. Chan--Gaddis--Won--Zhang \cite[Lemma 1.12(2)]{CGWZ} obtain a tensor-product formula for the top modified discriminant under quasi-basis hypotheses. In our setting passing to the reflexive hull loses the local information. Indeed, for $1\le j\le d^2$,
\[
 J_j^{**}=\bigcap_{\operatorname{ht}\mathfrak p=1}(J_j)_{\mathfrak p}=Z,
\]
since the matrix trace pairing is perfect in codimension one. We keep the evaluation ideals themselves.

Fix a closed point $y$ of the full center. Put $R=\widehat{Z_{\mathfrak m_y}}$, $\mathcal E=\W\otimes_Z R$ and $M^*=\operatorname{Hom}_R(M,R)$. The ring $R$ is a normal domain by excellence. Let $E_i(M)$ be the ideal of $i$-minors of the evaluation pairing $M\times M^*\to R$, with $E_0(M)=R$ and $E_i(M)=0$ above the generic rank.

\begin{prop}
For any finite module decomposition $\mathcal E=\bigoplus_{\nu=1}^m M_\nu$ one has
\[
 J_jR=\sum_{i_1+\cdots+i_m=j}\prod_{\nu=1}^m E_{i_\nu}(M_\nu).
\]
If $\mathcal E=R^f\oplus M$ with $M$ having no free summand, then $f$ is exactly the rank of the reduced trace matrix at $y$, and
$J_jR=E_{\max(0,j-f)}(M)$.
\end{prop}
\begin{proof}
Step 3 of Theorem~\ref{global} and flat base change identify $\mathcal E$ with $\mathcal E^*$ by the trace pairing.
We can now use generators of $\mathcal E^*$ independently in the second argument. Taking generators adapted to the direct sums on both sides gives a block diagonal evaluation matrix. A nonzero minor must select equal numbers of rows and columns in each block, and every such product occurs. This proves the formula. The free block has an identity matrix. The ideals $E_i$ decrease by Laplace expansion. Every evaluation on $M$ lies in the maximal ideal since a unit value would split off a free copy of $R$. These observations give both remaining assertions.
\end{proof}

For example, lift a complete orthogonal family of primitive idempotents through the radical of $\mathcal E$ (a finite algebra over a complete local ring is semiperfect). Then $\mathcal E=\bigoplus_{u,v}e_u\mathcal E e_v$. If the idempotents have ranks $m_u$ after passage to a splitting field of the generic fiber, the corners have ranks $m_um_v$. The trace pairs opposite corners perfectly in the module-dual sense. Higher ranks are possible, and splitting the generic fiber alone does not give a quasi-basis over $R$.

\begin{cor}
If $\mathcal E$ admits a quasi-basis over $R$ (a generic basis whose lines contain a generating set), write $\mathcal E=\bigoplus_{\nu=1}^{d^2}L_\nu$ with $L_\nu$ fractional ideals. Then
\[
 J_jR=\sum_{|S|=j}\prod_{\nu\in S} L_\nu L_\nu^{-1},
 \qquad L^{-1}=\{a\in\operatorname{Frac}(R):aL\subseteq R\}.
\]
\end{cor}
\begin{proof}
Group the module generators by the lines of the generic basis. Their spans are independent and identify with fractional ideals. Evaluation on each has entry ideal $LL^{-1}$ and generic rank one. Apply the proposition.
\end{proof}

\section{Higher discriminants and modular representations}
The previous section computes rank by a free summand count. We next explain why the same integer can be calculated from a single induced representation. We use the center-compatible slice realization of \cite[Theorem 9.2(v)]{GTM} throughout Sections~9--11. We record its action on both parts of the center before applying it to a trace.
\subsection{The rank of the specialized pairing}
Let $y\in\widetilde S$ be a closed point. Put $\mathcal W_y=\mathcal W/\m_y\mathcal W$ and write $T_y$ for the reduction of $\trd$ modulo $\m_y$. This is well defined by $Z$-linearity. In this section $\MD_j$ abbreviates $\MD_j(\mathcal W/Z,\trd)$. We ask for which $j$ all the generators of this ideal vanish at $y$.

Choose any finite list of $Z$-module generators of $\mathcal W$. Their images span $\mathcal W_y$, possibly with relations. By multilinearity in the two lists of arguments, the size-$j$ minors of their trace matrix generate $\MD_j$. After specialization, the matrix has the same rank as the pairing on $\mathcal W_y$, since the map from the vector space on the generators to $\mathcal W_y$ is surjective. Thus $y\in V(\MD_j)$ if and only if the rank is strictly less than $j$.

Let $J(\mathcal W_y)$ be the Jacobson radical and let $V$ run through the isomorphism classes of simple $\mathcal W_y$-modules. By \cite[Proposition~3.5(b) and Main Theorem (d)]{BY}, the reduced trace specializes to a sum of ordinary traces. More explicitly, it kills the radical and induces on the semisimple quotient the functional
\[
 \mathcal W_y/J(\mathcal W_y)\simeq
 \prod_V\operatorname{End}_{\kk}(V),\qquad
 (A_V)_V\longmapsto\sum_V c_V\operatorname{tr}(A_V),
 \qquad c_V\in\kk.
\]
Since the radical is an ideal, it pairs to zero with all of $\mathcal W_y$. Different matrix factors also pair to zero with one another. On a factor with $c_V\ne0$ the matrix-unit calculation of Theorem~\ref{main} gives a perfect pairing of rank $(\dim V)^2$. A factor with $c_V=0$ contributes nothing. Hence
\begin{equation}\label{rank}
 y\in V(\MD_j)\quad\Longleftrightarrow\quad
 \sum_{c_V\ne0}(\dim V)^2<j.
\end{equation}

There are two distinct ways in which characteristic $p$ enters this calculation. If the trace is realized by a module, additivity along a composition series gives $c_V$ equal to the composition multiplicity of $V$ reduced modulo $p$. Such a coefficient can vanish. In contrast, if $p$ divides $\dim V$, the ordinary trace of the identity is zero but the trace of a diagonal matrix unit is still one. Thus knowing only the dimensions of the simple modules need not determine the rank. We now compute these coefficients individually and give an example in which one of them vanishes.

\subsection{Individual coefficients and an example of cancellation}
Fix $y$ and use $A_y,M_y,b_y,\lambda$ from Section~8.1. Here are two ways to interpret the scalar $c_V$ in \eqref{rank}. The first uses only the preceding argument. Choose a primitive idempotent $\epsilon$ of $M_y$ mapping to a rank-one matrix unit in the simple factor indexed by $V$ of the semisimple quotient. Such lifts exist in a finite-dimensional algebra. The pairing $\lambda\circ\trd$ remains perfect on the $p$-central fiber by Step~3 of Theorem~\ref{global}. In particular,
\[
 c_V=\trd(\epsilon)(y)
     =(\lambda\circ\trd)(b_y\epsilon),
\]
where both maps on the right are reduced modulo $\m_x$. The second description below uses the enveloping algebra and gives the scalar as a composition multiplicity.

\smallskip
\noindent\textbf{Central action in the slice realization.}
Put $d_e=(N^2-D)/2$ and let $U_S$ denote the base change of $U(\gl_N)$ along the restriction of its $p$-center to the twisted slice $S$. We use the matrix realization
\begin{equation}\label{slice-matrix}
 U_S\simeq\Mat_{p^{d_e}}(\W).
\end{equation}
For the $p$-center, the equivariance in \cite[Theorem~9.2(iv)]{GTM} passes to the quotient imposing the equations of the transverse space in part~(v) of that theorem. Thus $C$ acts by the given scalar coordinates. For a Harish--Chandra central element $z$, let $1_\chi$ be the cyclic Whittaker vector in the construction before this quotient. Its image $z1_\chi$ is the projected class $\operatorname{pr}_\chi(z)$. Since
\[
 z(u1_\chi)=u(z1_\chi)=(u1_\chi)\operatorname{pr}_\chi(z),
\]
the action descends to the scalar matrix with this entry. In particular \cite[Lemma~4.4]{GT} identifies the images of the coefficients of $\mathcal C_N$ with the coefficients of $Q$. These two sets of coordinates generate $Z$ by \eqref{fiber}. Hence the central base change and the matrix presentation use the same full character, including its Harish--Chandra label.

\begin{prop}\label{baby}
Take the ordinary $p$-character $\eta$ corresponding to $x$ and choose a basis making its trace-pairing matrix upper triangular. For the upper Borel choose a weight $\lambda_0$ satisfying the reduced Cartan relations and $Q_{\lambda_0}=Q$ in \eqref{capelli-weight}. Let $Z_\eta(\lambda_0)$ be the corresponding baby Verma module for $U_\eta(\gl_N)$. If $L_V$ corresponds to $V$ under reduced Skryabin equivalence, then
\[
 c_V=[Z_\eta(\lambda_0):L_V]\pmod p .
\]
Here the integer on the right is mapped into $\kk$. The equality concerns the trace and does not require the baby Verma module to be semisimple.
\end{prop}
\begin{proof}
We first justify the trace assertion for $U(\gl_N)$. Vary upper triangular characters and ordered weights together, subject to $\lambda_i^p-\lambda_i=\eta(e_{ii})^p$. This parameter space is integral. Indeed, writing $z_i=\lambda_i-\eta(e_{ii})$ gives $\lambda_i=z_i^p$ and $\eta(e_{ii})=z_i^p-z_i$, with the strictly upper entries free. The positive root spaces have character zero. The induced modules form a free family by the truncated PBW basis in the negative root vectors. Their common dimension is $p^{N(N-1)/2}$.

The $p$-center acts by the prescribed character, and the Harish--Chandra generators act by their shifted highest-weight evaluations. The latter follows by triangular projection on the generating highest-weight vector (the generators are torus invariant) and centrality. Thus every central element acts by a scalar using the center presentation in \cite{SZ26} for $e=0$. The roots in \eqref{capelli-weight} have the prescribed Artin--Schreier images. Every compatible $Q$ occurs by ordering its roots above the diagonal entries and undoing the integral shift.

On the dense open where the diagonal entries are pairwise distinct the central character is Azumaya, so the module, of dimension the PI degree, has ordinary trace equal to the reduced trace. Both trace functions on any fixed element are regular on the parameter space. Equality therefore extends to every point. Conjugation transports the result to the original character.

It remains to compare the two traces at the same character. The reduced trace on $U(\gl_N)$ is linear over its center, so base change gives a map $U_S\to Z$ using the description of the center in \cite[Theorem~1.2]{SZ26}. The other map sends a matrix $(a_{ij})$ in \eqref{slice-matrix} to $\sum_i\trd(a_{ii})$. They agree on the dense regular semisimple locus, where at each full central character both are ordinary matrix traces. Since $Z$ is a domain they agree everywhere.

Now reduce both maps modulo $\m_y$. The baby Verma module has the prescribed scalar action of the center, so its ordinary trace factors through the same full central quotient. This quotient is $\Mat_{p^{d_e}}(\W_y)$ by \eqref{slice-matrix}. For $a\in\W_y$ evaluate on $e_{11}\otimes a$. The corresponding simple $L_V$ is the column module $\kk^{p^{d_e}}\otimes V$, and this element has trace $\operatorname{tr}_V(a)$ on it. Consequently
\[
 T_y(a)=\sum_V[Z_\eta(\lambda_0):L_V]\operatorname{tr}_V(a).
\]
A rank-one diagonal matrix unit in a single factor of the semisimple quotient separates that simple trace from all the others. This proves the coefficient formula without dividing by $p^{d_e}$.
\end{proof}

\subsection*{A coefficient which vanishes}
Let $p=2$, $e=0$ in $\gl_3$, $\eta=0$ and $\lambda_0=0$. The shifted roots are $0,1,0$ up to common translation. The baby Verma has dimension eight. Its highest vector $v$ gives the trivial simple quotient. The two nonzero vectors $e_{21}v$ and $e_{32}v$ are highest-weight vectors since commuting the positive simple generators past them gives zero since the diagonal weight is zero. Their weights in $\FF_2^3$ are $110$ and $011$.

For clarity, the simple heads for these two weights are $\bigwedge^2\kk^3$ and $\det\otimes\kk^3$, respectively. They have these highest weights modulo two, and their matrix-unit actions give irreducibility. Uniqueness of the simple head at zero character can be seen as follows. The induced module is regular over the local restricted enveloping algebra of the negative nilradical, so every proper submodule lies in its augmentation ideal under this identification. The sum of proper submodules is still proper. The two heads are distinct since the highest lines have different weights. Both must occur as composition factors of the eight-dimensional module.

These three factors account for seven dimensions. Any remaining one-dimensional factor must have all diagonal weights equal because the derived Lie algebra acts trivially. The identity matrix acts as zero and $3=1$ in $\kk$, so that factor is trivial. Hence the multiplicities are $2,1,1$, and the trace coefficients are $0,1,1$. The specialized rank is $18$, although the semisimple quotient has dimension $19$. In particular $J_{18}$ is a unit locally and $J_{19}$ vanishes at the point. One can check the rank directly without identifying composition factors. On the eight PBW monomials $e_{21}^i e_{31}^j e_{32}^k v$ with $0\le i,j,k<2$, form the nine action matrices. Closing their span with the identity under multiplication by these matrices gives a $32$-dimensional image algebra. Row reduction over $\FF_2$ of the ordinary trace pairing on this image gives rank $18$. This is a case where discarding the trace coefficients would predict the wrong threshold.

\subsection{Scalar clusters and a digit test}
Consider $e=0$ in $\gl_{n+1}$ at zero $p$-character with $p>2$ and $p\nmid n+1$. Fix the central scalar action corresponding to Hardesty's singular block \cite[(2.10)--(2.12)]{H}. Its shifted weights have one exceptional coordinate and $n$ equal coordinates, up to a common translation. Write $L_0,\ldots,L_n$ for the simples in his indexing. Here $n+1$ is the cluster size, unrelated to the number of rows of a general pyramid.

\begin{prop}
Write $n=\sum n_i p^i$ and $j=\sum j_i p^i$. The coefficient of the ordinary trace on $L_j$ in the specialized reduced trace is
\[
 c_j=\binom nj\bmod p=\prod_i\binom{n_i}{j_i}\bmod p.
\]
Precisely $\prod_i(n_i+1)$ simples contribute. At this character the rank and the first vanishing minor size are respectively
\[
 R_0=\sum_{j:\,j_i\le n_i\ \forall i}(\dim L_j)^2,\qquad R_0+1.
\]
\end{prop}
\begin{proof}
Since $p\nmid n+1$, the restricted Lie algebra splits as $\mathfrak{sl}_{n+1}$ and a central torus. Fixing the torus character leaves the same multiplicities. Hardesty \cite[Proposition 4.7 and Remark 2.3]{H} gives $[Z(\lambda_s):L_j]=\binom nj$ for each baby Verma in this block. Proposition~\ref{baby} gives the first equality after reduction modulo $p$.

In $\F_p[T]$, $(1+T)^n=\prod_i(1+T^{p^i})^{n_i}$. Comparing coefficients proves Lucas's formula and the count. On a full matrix block any nonzero scalar multiple of the ordinary trace pairing is perfect, even when $p$ divides its size. The radical maps to zero in this trace pairing, giving the asserted integer rank.
\end{proof}

\subsection*{An infinite family and a numerical check}
Taking $n=p^s$, $s\ge1$, leaves just the two endpoint simples. For $p=3$, $n=3$, Hardesty's Corollary 4.3 and the Weyl dimension formula give
\[
\begin{array}{c|c|r|r|r}
 j&\text{successive shifted differences}&\dim L_j&[Z:L_j]&c_j\\ \hline
0&(1,3,3)&126&1&1\\
1&(2,1,3)&36&3&0\\
2&(3,2,1)&45&3&0\\
3&(3,3,2)&360&1&1
\end{array}
\]
Indeed the dimension for differences $(u,v,w)$ is $uvw(u+v)(v+w)(u+v+w)/12$. The multiplicity-weighted sum is $729=3^6$. The semisimple quotient has dimension $148797$, whereas the trace rank is $145476$. Thus $J_{145477}$ vanishes at the point. For the scalar triple $n=2$, $p>3$, the multiplicities are $1,2,1$ and all three contribute in this block.  This argument gives ranks, not the completed ideals at a scalar triple or a classification of all singular blocks.

\subsection{The rank-two case, \texorpdfstring{$U(\mathfrak{gl}_2)$}{U(gl2)}}
Take $e=0$ and $N=2$. Then $D=4$, $d=p$ and $\mathcal W=U(\mathfrak{gl}_2)$. For $X=\left(\begin{smallmatrix}x&y\\z&w\end{smallmatrix}\right)$ the characteristic polynomial in a variable $v$ is $v^2-(x+w)v+xw-yz$. Its discriminant is $(x-w)^2+4yz$, so Theorem~\ref{main} gives
\[
 \operatorname{disc}(\mathcal W/C,\tau)
 \doteqs\big((x-w)^2+4yz\big)^{p^3(p-1)/2}.
\]
Over the full center, the Jordan condition forces $X$ to be scalar. At such a point the two lifts in $Q$ determine at most one nonzero sign class. The components $\cD_a$ are consequently pairwise disjoint. This permits an exact ideal calculation, including the exponents.

\begin{cor}\label{gl2}
For each sign class choose an integer representative $1\le a\le p-1$ and put $r_a=a^2+(p-a)^2$. For $1\le j\le p^2$,
\[
 \MD_j(U(\mathfrak{gl}_2)/Z,\trd)
 =\prod_{a\in\F_p^\times/\{\pm1\}}
 I(\cD_a)^{\max(0,j-r_a)}.
\]
At each point of $\cD_a$ there are two simple modules up to isomorphism, of dimensions $a$ and $p-a$. Both trace coefficients are one.
\end{cor}
\begin{proof}
We use the independent computations of Theorems~\ref{ideals} and~\ref{gaps} below. We explain how they give the exponents, since the rank criterion \eqref{rank} alone determines only the zero sets.

\emph{Step 1. Separate the components on the cover.}
Use the finite faithfully flat \'etale extension $B$ of Section~12. Here $Q$ is a monic quadratic, $g_i=-Q(-s-i)$, and $x_+x_-=\prod_i g_i$. A point where the top pairing degenerates has $x_+=x_-=0$ and at least two distinct indices with $g_i=0$, by Theorem~\ref{gaps} and \eqref{rank}. A quadratic allows at most two. For distinct $i,k\in\F_p$ put
\[
 \mathfrak l_{ik}=(x_+,x_-,g_i,g_k)\subset B.
\]
The two evaluation conditions force $Q(u)=(u+s+i)(u+s+k)$. Indeed, the two equations for its lower coefficients are linear with determinant $\pm(k-i)$, a unit. Thus $B/\mathfrak l_{ik}\simeq\kk[s]$, and different unordered pairs give disjoint lines, since three distinct roots are impossible. The two roots differ by $\pm(k-i)$, so the inverse image of $\cD_a$ is the union of these lines with $k-i=\pm a$. This also holds scheme-theoretically for the reduced component because an \'etale extension of a reduced algebra is reduced.

\smallskip
\emph{Step 2. Compute the local contribution of a line.}
Localize at a point on the line indexed by $\{i,k\}$. All $g_h$ with $h\ne i,k$ are units there. Cutting the edges at $i$ and $k$ on the cycle of Section~12 leaves two paths of lengths $a$ and $p-a$, counted in vertices. For distinct vertices $v,w$, the ideal $J_{vw}$ of Theorem~\ref{ideals} is generated by $x_+,x_-$ and the two products of edge labels along the complementary arcs.
If the vertices lie in one path, one arc contains no cut and gives a unit. If they lie in different paths, each arc contains one cut and its product is a unit times $g_i$ or $g_k$. Thus the local ideal is respectively the unit ideal or $\mathfrak l_{ik}$. The diagonal pairs give unit ideals as well.

\smallskip
\emph{Step 3. Count ordered pairs and descend.}
There are $a^2+(p-a)^2=r_a$ ordered pairs within the two paths. In a product of $j$ distinct ordered-pair ideals we must therefore use at least $\max(0,j-r_a)$ copies of $\mathfrak l_{ik}$. This minimum is attained by choosing as many unit ideals as possible. Since larger powers are contained in smaller powers, the sum of all products in Theorem~\ref{ideals} is exactly $\mathfrak l_{ik}^{\max(0,j-r_a)}$ locally.

Away from the lines the top pairing has full rank, so all the ideals under consideration are locally the unit ideal. The proposed product formula now holds at every maximal ideal of $B$, and faithful flatness gives equality over $Z$. The path description and the trace coefficients follow from Theorem~\ref{gaps}.
\end{proof}

\begin{samepage}
For $p=5$ the two partitions of the cycle are $1+4$ and $2+3$. The rank is the sum of the squares of the parts, and the exponent in the top ideal is the difference between $25$ and that rank.
\[
\begin{array}{lccc}
\toprule
\text{Locus}&\text{Simple dimensions}&\text{Trace rank}&
 \text{Order in }\MD_{25}\\
\midrule
\text{Azumaya}&5&25&0\\
\cD_1&1,4&17&8\\
\cD_2&2,3&13&12\\
\bottomrule
\end{array}
\]
Thus the zero sets are empty for $j\le13$, equal to $\cD_2$ for $14\le j\le17$, and equal to $\cD_1\cup\cD_2$ for $18\le j\le25$. For instance, $\MD_{18}=I(\cD_1)I(\cD_2)^5$ and $\MD_{25}=I(\cD_1)^8 I(\cD_2)^{12}$ have the same radical. The powers record information that is invisible in the list of zero sets.
\end{samepage}

\section{Completed local comparison and eigenvalue clusters}
We study the ideals of trace minors near a character with several distinct eigenvalues. To explain the role of parabolic induction here, it is useful to distinguish two constructions in the work of Goodwin, Topley and Westaway. In the proof of \cite[Theorem~3.9, Step~3]{GTW} they pass from a fixed $p$-character to the Levi subgroup centralizing its semisimple part. We use this same reduction on the closed fiber in Step~2 below. Their Proposition~5.1 gives a $p$-center-equivariant matrix realization over a family of characters. For Lusztig--Spaltenstein induction data, their Theorem~5.8 gives a dimension-preserving functor and a finite morphism on varieties of one-dimensional representations. For the application to minimal-dimensional modules in type $A$, see \cite[Remark~5.15]{GTW} and \cite[Corollary~1.2]{GTmin}.

Here we fix a full central character and work over its complete local ring. We need to track the Harish--Chandra roots within each eigenvalue cluster as well as the underlying $p$-character. This allows us to compare the ideals of trace minors of every size, retaining their multiplicities at intersections. We use the transverse space and the projected central generators of \eqref{slice-matrix}. We first identify the completed centers, compare the algebras after a finite faithfully flat extension, and then descend the ideals of minors.

Fix $y=(X,Q)$, let $D=\dim\gl_N^e$, $d=p^{(D-N)/2}$, and set
$A=\widehat C_X$, $R=\widehat Z_y$. For each distinct eigenvalue $\beta_i$ of $X$, let $m_i$ be its multiplicity and $e_i$ its nilpotent Jordan type after scalar translation, with the sign of the slice convention. Put
\[
 D_i=\dim\gl_{m_i}^{e_i},\quad d_i=p^{(D_i-m_i)/2},
 \qquad h=p^{(D-\sum_i D_i)/2}.
\]
Order the $s$ distinct eigenvalues and put $b_i=\sum_{k<i}m_k$, the number of positions preceding block $i$. Choose $\delta_i\in\kk$ with $\AS(\delta_i)=\beta_i$. Write $Q_i^{\rm glob}$ for the monic factor of $Q$ whose roots have Artin--Schreier image $\beta_i$, with their multiplicities. The polynomial for the translated block is
\begin{equation}\label{block-translation}
 Q_i^{\rm loc}(u)=Q_i^{\rm glob}(u+b_i+\delta_i).
\end{equation}
In particular a global root $t$ in this group becomes $t-b_i-\delta_i$. The term $b_i$ accounts for restarting the column numbering at one, and $\delta_i$ translates the matrix block by $-\beta_i I$. Indeed $\AS(t-b_i-\delta_i)=\AS(t)-\beta_i$. Let $R_i$ be the completed full center of $\W_i=U(\gl_{m_i},e_i)$ at this translated block and $Q_i^{\rm loc}$. In a formal family $Q_i^{\rm glob}$ will denote the unique monic lift of the indicated factor in the coprime factorization.

\begin{thm}\label{comparison}
There is a choice of coordinates with
\[
 R\simeq(\widehat\bigotimes_{\kk,i} R_i)[[w_1,\ldots,w_{D-\sum D_i}]].
\]
Let $G_i$ denote a reduced-trace pairing matrix on any finite list generating the corresponding completed algebra as an $R_i$-module. In these coordinates
\[
 \boxed{J_jR=I_j\left(\operatorname{Id}_{h^2}\otimes
                    G_1\otimes\cdots\otimes G_s\right),}
\]
where $I_j$ means the ideal of $j$-minors and the products of matrices are Kronecker products over $R$. For one subregular cluster with all other clusters cyclic the amplification is $d/p$. When both shift powers vanish and there are at least two cuts, Section~13 applies. With an invertible shift or a single path the trace pairing has full rank by Theorem~\ref{gaps}, so $J_jR=R$ for $1\le j\le d^2$.
\end{thm}

\begin{proof}
\emph{Step 1. Compare the completed centers.}
Hensel factorization of the characteristic polynomial over $A$ gives coprime monic factors. The corresponding projectors split the universal matrix into free summands. Choose bases reducing to Jordan bases. After the fixed translations, smoothness of the conjugation map from the group times each good slice at its distinguished point gives a formal conjugation into that slice. Concretely one lifts the pair consisting of the basis change and the slice point successively through $A/\m_A^n$.

The differential of the resulting map to the product of the block slices is surjective. Indeed the tangent space of the original slice surjects onto $\gl_N/[\gl_N,X]$ by transversality. On the rectangle from block $k$ to block $i$ with $k\ne i$, the map $U\mapsto X_iU-UX_k$ is the sum of $(\beta_i-\beta_k)U$ and a nilpotent operator, since left and right multiplication by the nilpotent parts commute. Thus this rectangle contributes nothing to the quotient. On the diagonal blocks the derivatives of the basis changes add only commutators. At the distinguished points the block slice tangents map isomorphically to the remaining quotients.

It follows that $D\ge\sum_iD_i$. The difference is even since $D\equiv N$ and $D_i\equiv m_i$ modulo two. The pulled-back block parameters are independent in $\m_A/\m_A^2$. Extend them to a basis there. As $A$ is a complete regular local $\kk$-algebra with residue field $\kk$, the chosen lifts give power series coordinates, with $D-\sum_iD_i$ extra parameters.

Apply Hensel factorization to the universal $Q$ over $R$. Distinct groups are coprime because their roots have distinct Artin--Schreier images. Uniqueness of factorization of the lifted coprime factors identifies $a_{m_i}(Q_i^{\rm glob})$ with the characteristic polynomial of the corresponding block. Translation by \eqref{block-translation} gives exactly the block equations for $X_i-\beta_i I$. Conversely, undo the translations and multiply the resulting factors to recover $Q$. These operations are inverse over the completed parameter ring by uniqueness of the Hensel lifts. They give the asserted isomorphism of completed centers before any inseparable extension.

\emph{Step 2. Conjugate and induce over a common base.}

Set $A'=A^{1/p}$ by adjoining $p$th roots of a regular system of parameters. Monomials in these roots with exponents less than $p$ form an $A$-basis since $\kk$ is perfect. Thus $A'$ is finite faithfully flat over $A$. The formal changes of basis in Step~1 lift entrywise through Frobenius to invertible matrices over $A'$. Conjugation by these lifts realizes the required change of twisted $p$-central coordinates and fixes the invariant Capelli coefficients. For now keep the scalar parts of the blocks unchanged.

Let $L$ be the block Levi, $P$ its upper block parabolic, and $b=\sum_{i<j}m_im_j$. Write $U_G,U_L,U_P$ for the enveloping algebras over $A'$ with the resulting $p$-central parameters imposed. The matrix of the parameter is block diagonal, so its functional vanishes on the upper nilradical. Killing this nilradical therefore respects the $p$-relations and gives a homomorphism $U_P\to U_L$. The restricted PBW basis for the opposite nilradical makes the induced module $E$ free of rank $p^b$ on the right. Left multiplication defines
\[
 E=U_G\otimes_{U_P}U_L,\qquad
 U_G\longrightarrow\operatorname{End}_{U_L}(E)\simeq\Mat_{p^b}(U_L).
\]
Both algebras in this map are free over $A'$ of rank $p^{N^2}$, since $2b+\sum_i m_i^2=N^2$. On the closed fiber the Levi centralizes the semisimple part, so parabolic induction is an equivalence \cite[Proposition 7.4]{J}. The left action map is an isomorphism there by the Morita double centralizer property. Its determinant is a unit over $A'$. This argument upgrades a closed-fiber equivalence to an actual family isomorphism.

\emph{Step 3. Compute the central map on the induced module.}
Write $\mathcal C_{m_i}^{(i)}$ for the Capelli polynomial in the $i$th Levi factor, with column numbering starting at one. On $E$ the action of $\mathcal C_N(u)$ is right multiplication by the central polynomial
\begin{equation}\label{capelli-block}
 \prod_i\mathcal C_{m_i}^{(i)}(u-b_i).
\end{equation}
To see this, act on $1\otimes1$ and expand the column determinant. In a term whose permutation does not preserve the blocks, choose the last column sent to a different block. Its row lies in an earlier block because all later blocks already use their own rows. The factors to the right are Levi elements and preserve $1\otimes U_L$. The chosen factor belongs to the upper nilradical and kills this subspace. Only permutations preserving every block remain. In block $i$ the diagonal summand at local column $r$ is $u+1-b_i-r$, giving \eqref{capelli-block}. Centrality and generation of $E$ by $1\otimes1$ extend the calculation to all of $E$.

On modules for the $i$th block, adding $\delta_i$ to each diagonal Lie generator changes its $p$-central value by $\delta_i^p-\delta_i=\beta_i$. This is the scalar twist by the trace character. Since $X=-\bar\eta$, the twisted matrix changes by $-\beta_i I$. The new Capelli polynomial is the old one evaluated at $u+\delta_i$. Thus the old polynomial at $u-b_i$ becomes the new polynomial at $u-b_i-\delta_i$. This proves \eqref{block-translation} for the central action over the whole family. For two singleton blocks the positional corrections are respectively zero and one.

\smallskip
\emph{Step 4. Select the prescribed full character.}
Use \eqref{slice-matrix} for the original slice and for each translated block. The two descriptions of the central map agree on $C$ by Step~1 and equivariance of the slice construction. They agree on the coefficients of $Q$ by \eqref{capelli-block} and \cite[Lemma~4.4]{GT}. This checks the entire center by \eqref{fiber}.

Since $Z$ is finite over $C$ and $A$ is complete local, we have
\[
 Z\otimes_C A\simeq\prod_{y'\mid X}\widehat{Z_{\m_{y'}}}.
\]
Let $\varepsilon_y$ denote the idempotent selecting the factor indexed by $y$. Modulo $\m_A$ it acts as the identity on the entire local Artinian factor of $Z/\m_X Z$ at $y$ and as zero on every other factor. In particular, selecting this summand retains the nilpotent structure of the fiber at $y$.

Under the central map just computed, the reduction of $\varepsilon_y$ selects the tuple of translated block characters in \eqref{block-translation} on the Levi side. Indeed the polynomial of the tuple recovers $Q$ uniquely by the disjointness of the groups of lifts. Idempotents lift uniquely in these finite commutative algebras over the complete local base, so the corresponding factors agree also before reduction. Base change to $A'$ preserves these factors because the extension is radicial and has unchanged residue field.

Put $R'=R\otimes_A A'$ and $B=\bigotimes_{i,R'}(\W_i\otimes_{Z(\W_i)}R')$, using the maps through $R_i$ of Step~1. With $c=(N^2-D)/2$ the preceding identifications give an $R'$-algebra isomorphism
\[
 \Mat_{p^c}(\W\otimes_ZR')\simeq\Mat_{p^c h}(B).
\]
Indeed $b+\sum_i(m_i^2-D_i)/2=c+\log_p h$. The images of the diagonal matrix units split the free right $B$-module of rank $p^ch$ into $p^c$ isomorphic summands. If $P_0$ is one of these, then $P_0^{\oplus p^c}\simeq B^{p^ch}$. The ring $B$ is finite over a complete local ring and hence semiperfect. Comparing the multiplicities of each indecomposable projective in this identity gives $P_0\simeq B^h$. Taking a corner now identifies $\W\otimes_Z R'$ with $\Mat_h(B)$.

\smallskip
\emph{Step 5. Compare the trace maps and descend their minors.}
On the two sides of the corner isomorphism compare the base change of $\trd_{\W/Z}$ with the matrix trace composed with the tensor product of the base changes of the block reduced traces. Both have values in $R'$. The generic block matrices are regular semisimple by dominance of the block characteristic maps and independence of the slice parameters. Distinct blocks remain disjoint. Over the geometric generic point of $A'$ the central factors therefore split into products of fields, and on each corresponding matrix algebra both maps are the ordinary matrix trace. Since $R'$ is a direct summand of $Z\otimes_C A'$, it is torsion-free over $A'$. Equality follows over $R'$ itself. This argument uses the original trace maps and requires no normality assertion about $R'$.

Pairing opposite matrix units gives $h^2$ copies of the block tensor pairing, up to a permutation of columns. Multilinearity permits any finite generating lists and shows that modified minors commute with base change. The two ideals in the theorem thus agree after extension to $R'$. Since $R\to R'$ is faithfully flat, contraction gives equality in $R$. This descends the ideals without requiring descent of the chosen corner isomorphism.
\end{proof}

\subsection{More singular blocks and digit tests}
Suppose there are separated scalar clusters of sizes $n_i+1$ with $p>2$, $p\nmid n_i+1$. On each choose shifted coordinates with $n_i$ equal entries and one exceptional entry differing by $a_i\in\{1,\ldots,p-1\}$, in the convention of \cite[Remark 2.2]{H}. Allow other cyclic clusters. Write $L_{i,j}$ for the singular block labels of \cite{H} and $n_i=\sum_k n_{ik}p^k$.
\begin{prop}
For the corresponding simple indexed by $\mathbf j=(j_i)$ the reduced-trace coefficient is
\[
 c_{\mathbf j}=\prod_i\binom{n_i}{j_i}\pmod p.
\]
Exactly $\prod_{i,k}(n_{ik}+1)$ simples contribute. If $g=d/\prod_i p^{n_i(n_i+1)/2}$, the trace rank equals
\[
 g^2\prod_i\left(\sum_{j:\ j_k\le n_{ik}\ \forall k}(\dim L_{i,j})^2\right).
\]
\end{prop}
\begin{proof}
Translation by a scalar reduces each scalar $p$-character to zero. Hardesty \cite[Proposition 4.7]{H} gives the multiplicities at $a_i=1$. The same-facet translation equivalences in \cite[Remark 2.2]{H} transport the corresponding simples and baby Vermas (translation of standard modules within the facet, as in \cite[II.9.22]{JAG}). One can apply this first to the lifted modules and sum over $p$-shifts after restriction. Thus the multiplicities hold for each indicated $a_i$; dimensions must still be taken in the actual block. Remark 2.3 gives the general linear setting.

The baby Verma trace specializes to reduced trace by the integral diagonal family argument of Proposition~\ref{baby}. Additivity gives the multiplicities in the field. We use the algebra and trace identifications in Steps~4 and~5 of the proof of Theorem~\ref{comparison}. The residue field of $R'$ is still $\kk$. Reducing the corner isomorphism and the trace identity at its closed point therefore identifies the specialized functional with the ordinary matrix trace composed with the tensor product of the specialized block traces.

More explicitly, write $T_i$ for the specialized reduced trace on scalar cluster $i$. The cyclic clusters contribute ordinary matrix traces, which we absorb into the matrix factor of size $g$. On a pure tensor the resulting functional is
\[
 M\otimes\bigotimes_i u_i\ \longmapsto\
 \operatorname{tr}(M)\prod_i T_i(u_i).
\]
Taking $M=e_{11}$ gives trace one even if $p$ divides $g$. In each scalar cluster choose $u_i$ lifting a diagonal matrix unit of the factor labeled by $j_i$ and zero in the other simple factors. The displayed value is then $c_{\mathbf j}$, and each $T_i(u_i)$ is the corresponding binomial coefficient in $\kk$. This proves the product formula. The simple module with label $\mathbf j$ has dimension $g\prod_i\dim L_{i,j_i}$.

 Expanding $(1+z)^{n_i}=\prod_k(1+z^{p^k})^{n_{ik}}$ in the prime field proves the digit criterion. Summing squares of dimensions gives the stated rank.
\end{proof}
For instance at $p=3$ two separated scalar clusters of size four each with the indicated singular lifts have $16$ simple labels but only $4$ contribute. This extends the single-block test. It does not cover general partitions of the lift multiplicities.

\section{Separated double eigenvalues and their intersections}
Fix $y=(X,Q)$ above $x$. We now specialize the comparison to clusters of size at most two. The block labels here refer to the completed neighborhood of $y$.

Suppose the characteristic polynomial at $x$ has only simple and double roots. Call a double root \emph{active} at $y$ if it has two Jordan blocks and two distinct lifts in $Q$. Let $k$ be the number of active roots. Label them locally and write their nonzero differences up to sign as $a_1,\ldots,a_k$. For $1\le a\le p-1$ put
\[
 r_a=a^2+(p-a)^2,\qquad s_a=p^2-r_a=2a(p-a),\qquad h=d/p^k.
\]
Here $h$ denotes the amplification remaining after the smooth Azumaya factors of Theorem~\ref{comparison} have been absorbed into the matrix algebra. These expressions are unchanged by replacing $a$ by $p-a$. Work in the completed local ring $R_y=\widehat{Z_{\m_y}}$. Each active root gives a local branch. We require that the continued two-dimensional block be scalar and that its two lifts differ by the given sign class. Let $P_i$ be the reduced ideal of this branch.  Distinct marked roots can give distinct branches of the same global component.

\begin{thm}\label{sep}
Under the above multiplicity hypothesis, $h$ is an integer. For $T\subseteq\{1,\ldots,k\}$ put
\[
 b_T=h^2\prod_{i\in T}s_{a_i}\prod_{i\notin T}r_{a_i},
 \qquad P_T=\prod_{i\in T}P_i,\quad P_\varnothing=R_y.
\]
For $0\le j\le d^2$ we obtain the following equality of ideals.
\[
 \boxed{\displaystyle J_jR_y=
 \sum_{\substack{0\le n_T\le b_T\\ \sum_T n_T=j}}
       \prod_T P_T^{n_T}.}
\]
In particular the trace rank is $h^2\prod_i r_{a_i}$, and
\[
 J_{d^2}R_y=\prod_{i=1}^k P_i^{(d/p)^2s_{a_i}}\quad(k>0).
\]
With no active root all these ideals are units.
\end{thm}
\begin{proof}

By Theorem~\ref{comparison}, a simple root or a nonscalar double block contributes a smooth central factor. For a scalar double with equal lifts the symmetric Artin--Schreier map is \'etale at the pair. After translation to zero its linear terms in elementary symmetric coordinates are $-q_1,q_2$ up to a triangular change. This gives another smooth factor. Each of these factors is Azumaya at the chosen character and splits over the complete local base. Absorbing its matrix size into the comparison leaves $k$ active factors, each of PI degree $p$, and the integral amplification $h=d/p^k$.

On each active factor use the two distinct zero edges of Corollary~\ref{gl2}. Their evaluations are independent coordinates by the two-point Vandermonde determinant. Absorb the remaining unit into one shift variable in the presentation of Theorem~\ref{ideals}. Consequently
\[
 R_y\simeq\kk[[\mathbf t,(u_i,v_i,z_i,w_i)_{i=1}^k]]/
 (u_iv_i-z_iw_i:1\le i\le k),\qquad P_i=(u_i,v_i,z_i,w_i).
\]
The coordinates $\mathbf t$ are smooth parameters. Passing to the indicated \'etale cover at a chosen lift preserves the completed local ring. The use of the reduced branch ideal here matters because scalar matrix equations alone may retain ramification.

In the trace pairing of the $i$th active factor the complementary arcs of Theorem~\ref{ideals} give $r_{a_i}$ blocks with unit entry ideal and $s_{a_i}$ blocks with entry ideal $P_i$. Each block has vanishing two-minors. Pairing opposite matrix units contributes $h^2$ copies of this tensor product.

Tensoring lists gives a block matrix whose blocks are Kronecker products. Each product block has all size-two minors zero because in each factor the two products in the minor agree, hence they agree after multiplication. Its entry ideal is the product of the entry ideals of its factors. A block using nonunit choices exactly in $T$ has ideal $P_T$ and occurs $b_T$ times. The minor argument of Theorem~\ref{ideals}, now gives the displayed sum.  Only the empty subset contributes to the rank at the closed point. For the top ideal the exponent of $P_i$ is
\[
 \sum_{T\ni i}b_T=h^2s_{a_i}\prod_{\nu\ne i}(r_{a_\nu}+s_{a_\nu})
 =(d/p)^2s_{a_i}.
\]
\end{proof}

\subsection*{The contribution of every height-three component}
Fix $1\le j\le d^2$. Let $\mathfrak p_a=I(\cD_a)$ for a nonregular pyramid. On the open set of Section~6 where there is a single double eigenvalue and all remaining roots are simple and different from it, a point of $\cD_a$ has $k=1$. Theorem~\ref{sep} gives, with $R_a=(d/p)^2 r_a$,
\[
 J_j Z_{\mathfrak p_a}=
 (\mathfrak p_a Z_{\mathfrak p_a})^{\max(0,j-R_a)}.
\]
Indeed one can descend from completion at any such closed point by faithful flatness and then localize. The marked-root construction gives a nonempty open set of these points on each component. In particular,
\[
 J_j\ \subseteq\ \bigcap_a\mathfrak p_a^{(\max(0,j-R_a))},
\]
where parentheses denote symbolic powers and exponent zero means $Z$. This describes the height-three contribution only. Additional vanishing can occur at intersections even when all the displayed exponents are zero.

\subsection{Two independent branches}
The generic orders just found account for the individual branches. We now determine the additional order along their intersection. A product in Theorem~\ref{sep} has a cost in each branch, measured by its degree there. The smallest possible sum of those degrees need not be the sum of the two separate minima.
Write $R=R_y$ and $r_i=r_{a_i}$, $s_i=s_{a_i}$ for the branch counts. In the two-branch formula $Q$ denotes the second branch ideal. In the example below we revert to $Q(u)$ for the lifted polynomial.

For $k=2$ write $P=P_1$, $Q=P_2$. The multiplicities of $R,P,Q,PQ$ respectively are
\[
 n_0=h^2r_1r_2,\quad b=h^2s_1r_2,\quad c=h^2r_1s_2,\quad f=h^2s_1s_2.
\]
Write $x_+=\max(x,0)$ in the following formulas.
\begin{prop}\label{branches}
For $1\le j\le d^2$ put $t=(j-n_0)_+$ and
\[
 \alpha=(t-c)_+,\quad \beta=(t-b)_+,\quad
 \gamma=t+(t-b-c)_+,\quad \delta=\gamma-\alpha-\beta.
\]
Then $\delta\ge0$ and
\[
 \boxed{J_jR=P^\alpha Q^\beta(P+Q)^\delta
       =P^\alpha\cap Q^\beta\cap(P+Q)^\gamma.}
\]
This is a primary decomposition. Omit powers with exponent zero and omit the last factor if $\delta=0$.
\end{prop}
\begin{proof}
Replacing a nonunit choice by an unused unit enlarges the product ideal. Thus it suffices to select $t$ nonunit positions. If $t\le b+c$, each $PQ$ can in turn be replaced by an unused $P$ or $Q$. The remaining products are $P^iQ^{t-i}$ for $\alpha\le i\le t-\beta$. Summation gives the first formula. If $t>b+c$, use all $b+c$ single positions and $t-b-c$ double positions. The result is $P^{t-c}Q^{t-b}$ and $\delta=0$.

Grade by total degree in each node separately. The defining relations are homogeneous, so this gives a unique expansion into bihomogeneous pieces with smooth power series coefficients. Membership in the product on the left requires exactly that every nonzero piece of bidegree $(l,m)$ satisfy
\[
 l\ge\alpha,\qquad m\ge\beta,\qquad l+m\ge\gamma.
\]
Indeed the excess degrees after removing $\alpha,\beta$ can supply $\delta$ further factors. These are precisely the three intersection conditions. The argument works for series by completeness and closedness of ideals.

For any sum of node ideals the associated graded ring is the polynomial ring in the selected node variables over the remaining complete ring, modulo the selected quadrics. It is a domain. Indeed each node embeds by $(u,v,z,w)\mapsto(ac,bd,ad,bc)$ using separate variables for separate nodes. Monomials reduced to exclude $uv$ have distinct images, also for formal series. Thus orders add under multiplication, proving that positive powers are primary. When $\delta>0$ the bidegree $(\alpha,\beta)$ witnesses necessity of the last factor. Arbitrarily high degree in the other node witnesses necessity of each positive individual bound.
\end{proof}

\subsection*{A genuine intersection in the two-row rectangle}
Take the pyramid $(2,2)$, $p=5$, so $d=25$. In the coordinates of Section 7 choose $P(z)=z(z-\beta)I_2$ with $\beta\ne0$, and
\[
 Q(u)=u(u-1)(u-t)(u-t-2),\qquad t^5-t=\beta.
\]
Then $a_4(Q)=\det P$, and both roots of the scalar quadratic give two blocks of size one. Their lift differences are $1$ and $2$. In the completed local ring the branch ideals $P_1,P_2$ correspond to the two different global components. Here $h=1$ and the block counts are
\[
\begin{array}{c|rrrr}
\text{ideal}&R_y&P_1&P_2&P_1P_2\\\hline
\text{count}&17\cdot13&8\cdot13&17\cdot12&8\cdot12\\
 &221&104&204&96
\end{array}
\]
They sum to $625$. The first nonunit ideal and the top ideal are therefore
\[
 J_{221}R_y=R_y,\qquad J_{222}R_y=P_1+P_2,\qquad
 J_{625}R_y=P_1^{200}P_2^{300}.
\]
The generic ranks along the two components are $425$ and $325$. Thus $J_{222}$ is a unit generically on each component but is proper at their intersection. This rules out a general formula using only intersections of the component symbolic powers determined by the generic orders.

For the two-branch formula take $P=P_1$ and $Q=P_2$, so that $(n_0,b,c,f)=(221,104,204,96)$. At size $430$ we have $t=209$, giving

\[
 J_{430}R=P^5Q^{105}(P+Q)^{99}
 =P^5\cap Q^{105}\cap(P+Q)^{209}.
\]
The element $u_1^5u_2^{105}$ passes both separate branch tests but has total degree $110<209$. Hence the third component is indispensable. Its radical strictly contains both minimal primes, so it is embedded. More generally both individual bounds and the extra total degree bound are necessary precisely for $426\le j\le528$ in this example.

\subsection{Any number of independent branches}
For $1\le j\le d^2$ we give a finite primary decomposition procedure under the same local assumptions. It can also be used with different block counts. Form the finite set
\[
 \mathcal D_j=\left\{\left(\sum_{T\ni i}n_T\right)_{i=1}^k:
       0\le n_T\le b_T,\ n_T\in\mathbb Z,\ \sum_T n_T=j\right\}.
\]
Discard all vectors that strictly dominate another vector in the coordinatewise order. For the remaining set put $M_i=\max_{a\in\mathcal D_j}a_i$. In the finite grid
$\prod_i\{0,\ldots,M_i-1,\infty\}$, using only $\infty$ when $M_i=0$, let $\mathcal V$ consist of the maximal vectors $v$ for which no $a\in\mathcal D_j$ satisfies $a\le v$.

\begin{prop}
With the empty intersection interpreted as $R$, one has
\[
 J_jR=\bigcap_{v\in\mathcal V}
       \left(\sum_{i:v_i<\infty} P_i^{v_i+1}\right).
\]
Each factor is primary with radical $\sum_{i:v_i<\infty}P_i$. Factors with the same radical may be intersected into a single primary ideal.
\end{prop}
\begin{proof}
A multidegree occurs in the ideal exactly when it dominates one of the allowed vectors $a$. Replacing coordinates at least $M_i$ by $\infty$ preserves this test. An excluded degree therefore lies below some maximal excluded $v$, precisely the condition for failing membership in its displayed factor. This proves equality by the homogeneous expansion used above.

Modulo a factor, the selected nodes are truncated in their separate degrees. The quotient is finite free over the domain formed by the untouched nodes and smooth parameters. The ideal of positive selected degree is nilpotent, with quotient that domain. Multiplication by any element outside this ideal is injective, since on the lowest nonzero selected degree it acts by a nonzero scalar from the domain on a free module. This proves the primary ideal assertion.
\end{proof}

\section{Subregular finite \texorpdfstring{$W$}{W}-algebras}
Let $N\ge2$ and choose the left-aligned pyramid with row lengths $(1,N-1)$. Its first column has height two and its other $N-2$ columns have height one. The centralizer dimension formula of Section~2.1 gives $D=N+2$, so $d=p$. In particular, the size of the generic matrix algebra is independent of $N$.

We will compute the trace minors over the full center in three steps. First we present the algebra using one diagonal generator and two shift operators. Next we separate the possible eigenvalues of the diagonal generator by a finite \'etale extension. Finally we compute the trace on the resulting matrix blocks. Throughout this calculation the coefficients of the Harish--Chandra polynomial remain variables, so we can specialize the formulas even when several roots coincide.

\subsection{A generalized Weyl algebra presentation}
Here $s_{12}=N-2$ and $s_{21}=0$. The first allowed upper and lower modes are consequently $N-1$ and $1$. Put
\[
 h=D_1^{(1)},\qquad E=E_1^{(N-1)},\qquad F=F_1^{(1)}.
\]
Since the first row has length one, $D_1(u)=1+h/u$. Write the central polynomial of \cite[(4.5), Lemma~4.1]{GT} as
\[
 Q(u)=u(u-1)^{N-1}D_1(u)D_2(u-1)
     =u^N+q_1u^{N-1}+\cdots+q_N.
\]
As in Section~2.1, the $q_i$ denote the coefficients of $Q$. Put $K=\kk[q_1,\ldots,q_N]$ and $g(v)=-Q(-v)$. The symbol $K$ in this section denotes a polynomial ring.

\begin{prop}\label{gwa}
Over $K$, the algebra $\mathcal W$ is generated by $h,E,F$ with defining relations
\[
 [h,E]=E,\qquad [h,F]=-F,\qquad FE=g(h),\qquad EF=g(h-1).
\]
Put $H=h^p-h$, $x_+=E^p$ and $x_-=F^p$. Then
\[
 Z=K[H,x_+,x_-]/(x_+x_--G(H)),\qquad
 G(h^p-h)=\prod_{i\in\F_p}g(h+i).
\]
Here $G$ is the unique polynomial over $K$ determined by the second identity.
\end{prop}
\begin{proof}
\emph{Step 1. Recover the diagonal generators.}
The truncated PBW generating set of \cite{GT} consists of $h,E,F$ and $D_2^{(1)},\ldots,D_2^{(N-1)}$. Replacing $u$ by $v+1$ in the formula for $Q$ gives
\[
 D_2(v)=\frac{Q(v+1)}{(v+1+h)v^{N-1}}.
\]
Expansion at infinity gives each coefficient in $K[h]$, since the denominator becomes a series of constant term one after removal of its leading power. This proves generation. The algebraic independence of the $q_i$ follows from the Harish--Chandra center theorem.

\smallskip
\emph{Step 2. Compute the two products.}
Use the injective Miura map of \cite{I,GT} with the column normalization of \cite[Sect.~11]{I}. Denote the matrix units in the first column factor $U(\mathfrak{gl}_2)$ by $\left(\begin{smallmatrix}a&b\\c&d_0\end{smallmatrix}\right)$ and the generators of the singleton factors by $v_1,\ldots,v_{N-2}$. The $v_j$ commute with each other and with the first factor. In this realization,
\[
 \begin{aligned}
 h&=a,\qquad F=c,\qquad E=\prod_{j=1}^{N-2}(v_j+1-a)b,\\
 Q(u)&=\big((u+a)(u-1+d_0)-cb\big)\prod_{j=1}^{N-2}(u+v_j).
 \end{aligned}
\]
We give the calculation to keep track of the shift by one. For a single column the generating matrix is $I_2+u^{-1}\left(\begin{smallmatrix}a&b\\c&d_0\end{smallmatrix}\right)$. Gauss factorization gives upper series $(u+a)^{-1}b$ and
\[
 D_2(v)=1+d_0/v-v^{-1}c(v+a)^{-1}b.
\]
Substituting $v=u-1$ and using $(u+a)c=c(u-1+a)$ gives the quadratic factor in $Q(u)$. For each additional right column the right baby comultiplication multiplies $D_2(v)$ by $1+(v_j+1)/v$, while $h$ and $F$ are unchanged. After clearing the extra factor of $u-1$, this contributes $u+v_j$ to $Q$.

For the upper series the same operation sends each retained coefficient of index $r$ to the previous coefficient of index $r$ plus $v_j+1$ times the previous coefficient of index $r-1$. After $j$ singleton columns the allowed indices start at $j+1$. For $r\ge j+1$ both indices on the preceding level are allowed. Thus the first retained coefficient at the last level can be read from
\[
 (u+a)^{-1}\prod_{j=1}^{N-2}\bigl(1+(v_j+1)/u\bigr)b.
\]
Expanding $(u+a)^{-1}=\sum_{k\ge0}(-a)^ku^{-k-1}$ gives the asserted coefficient of $u^{-(N-1)}$. In the case $N=2$ the empty products are one.

Now $[a,b]=b$ and $[a,c]=-c$ give the two weight relations. Since $f(a)b=bf(a+1)$ for a polynomial $f$, we find
\[
 FE=cb\prod_j(v_j-a)=-Q(-a)=g(h).
\]
Here $cb$ commutes with $a$, so the substitution into $Q$ is legitimate. Finally $(EF)E=E(FE)=E g(h)=g(h-1)E$. Right cancellation in the domain $\mathcal W$ gives $EF=g(h-1)$.

\smallskip
\emph{Step 3. Exclude additional relations.}
Move polynomials in $h$ to the left using $Ef(h)=f(h-1)E$ and $Ff(h)=f(h+1)F$. Each adjacent pair $EF$ or $FE$ can then be replaced by a polynomial in $h$. Hence the proposed presentation is spanned by the normal forms
\[
 1,\quad E^r,\quad F^r\quad(r\ge1)
 \qquad\text{over }K[h].
\]
We first check that $h$ is algebraically independent over $K$. In the Miura target the commuting elements
\[
 a,\quad a+d_0-1,\quad a(d_0-1)-cb,\quad v_1,\ldots,v_{N-2}
\]
are algebraically independent. For the first three, their leading PBW symbols are $a,a+d_0,ad_0-cb$ in the commutative polynomial ring. After setting $b=1$, these recover $a,d_0,c$, proving independence. The remaining symbols are independent variables. The last $N$ elements of this list are the two lower coefficients of the monic quadratic factor of $Q$ and the $N-2$ singleton parameters. They are integral over $K$, since in a splitting field they are polynomials in roots of the monic $Q$. Thus adjoining them to $K[a]$ preserves transcendence degree, and the list shows that this degree is $N+1$. This proves the assertion about $h$.

Give the Miura target the integer grading in which $b,c$ have degrees $1,-1$ and $a,d_0,v_j$ have degree zero. Then $K[h]$ has degree zero, and the displayed normal forms have distinct integer degrees, even when two of their weights agree modulo $p$. Each is nonzero in a domain. They are therefore independent over $K[h]$.

\smallskip
\emph{Step 4. Compute the center.}
The commutator with $h$ acts on $E^r$ and $F^r$ by $r$ and $-r$, respectively. Thus only multiples of $p$ can occur in the nonzero degrees of a central element. Both $E^p$ and $F^p$ commute with $h$. For example,
\[
 E^p F=E^{p-1}g(h-1)=g(h-p)E^{p-1}=FE^p.
\]
The calculation for $F^p$ is the same with the shift reversed. Hence $x_+$ and $x_-$ are central. Commuting a sum of the remaining normal forms with $E$ now forces every coefficient $f(h)$ to satisfy $f(h-1)=f(h)$.

The invariant ring of this translation is $K[H]$. Indeed, $H=h^p-h$ is invariant and each polynomial has a unique expansion $\sum_{j=0}^{p-1}a_j(H)h^j$ by monic division. If the largest nonzero index is $j>0$, subtracting the translate gives leading coefficient $j a_j(H)$ in degree $j-1$ over $K[H]$, a contradiction. Finally, iterating the product relations yields
\[
 F^p E^p=\prod_{i=0}^{p-1}g(h+i).
\]
Translation permutes these factors, so their product is a unique polynomial $G(H)$. Reducing mixed powers of $x_+$ and $x_-$ by this relation leaves independent normal forms by Step~3. This proves the presentation of $Z$.
\end{proof}

\subsection{A trace matrix after finite \'etale base change}
The equation $h^p-h=H$ suggests adjoining a single solution and indexing the others by $\F_p$. Set
\[
 B=Z[s]/(s^p-s-H),\qquad \mathcal W_B=\mathcal W\otimes_Z B,
 \qquad g_i=g(s+i)=-Q(-s-i).
\]
The extension is free of rank $p$ and \'etale, since the defining polynomial is monic with derivative $-1$. In particular it is faithfully flat. Eliminating $H$ gives
\[
 B=K[s,x_+,x_-]\Big/\Big(x_+x_--\prod_{i\in\F_p}g_i\Big).
\]
The relation is primitive and linear in $x_-$ over the factorial ring $K[s,x_+]$, since $x_+$ does not divide $\prod_i g_i$. It is therefore irreducible and $B$ is a domain. Inverting $x_+$ identifies $B[x_+^{-1}]$ with $K[s,x_+^{\pm1}]$.

The roots $s+i$ of $v^p-v-H$ have pairwise invertible differences. Lagrange interpolation gives the orthogonal idempotents
\[
 e_i=\prod_{k\in\F_p,\ k\ne i}\frac{h-(s+k)}{i-k},\qquad
 \sum_i e_i=1,\qquad h e_i=(s+i)e_i.
\]
These $e_i$ are elements of $\mathcal W_B$. The weight relations give $Ee_i=e_{i+1}E$ and $Fe_{i+1}=e_iF$. We may thus picture the indices as vertices of an oriented cycle. Traversing the edge from $i$ to $i+1$ by $E$ and returning by $F$ gives $FEe_i=g_i e_i$. Traversing the same edge in the reverse order gives $EFe_{i+1}=g_i e_{i+1}$.

For $i\ne j$, write $[i,j)$ for the successive edge indices beginning at $i$ and stopping just before $j$, advancing by $1$ modulo $p$. Define
\[
 U_{ij}=\prod_{k\in[i,j)}g_k,\qquad
 J_{ij}=(x_+,x_-,U_{ij},U_{ji})\subset B,\qquad J_{ii}=B.
\]
The complementary arcs partition the edges, so $U_{ij}U_{ji}=x_+x_-$. When $p=2$ the two edges have different indices even though they join the same vertices. For example, $J_{01}=(x_+,x_-,g_0,g_1)$ in that case.

\begin{thm}\label{ideals}
For every $1\le l\le p^2$, the modified discriminant ideal after extension to $B$ is
\[
 \MD_l(\mathcal W/Z,\trd)B
 =
 \sum_{\substack{T\subset\F_p\times\F_p\\|T|=l}}
 \prod_{(i,j)\in T}J_{ij}.
\]
The sum is over sets of distinct ordered pairs. The ideal over $Z$ is the contraction of this expression. In particular the top ideal extends to $\prod_{i\ne j}J_{ij}$.
\end{thm}
\begin{proof}
\emph{Step 1. Determine the trace on the diagonal idempotents.}
First work over $B[x_+^{-1}]$. Here $E$ is invertible, with inverse $x_+^{-1}E^{p-1}$, and $F=g(h)E^{-1}$. On a free module with basis $w_0,\ldots,w_{p-1}$ put
\[
 hw_i=(s+i)w_i,\quad Ew_i=w_{i+1}\ (i<p-1),\quad
 Ew_{p-1}=x_+w_0.
\]
Defining $F$ by the preceding formula gives $FE=g(h)$, $EF=g(h-1)$ and $F^p=x_+^{-1}\prod_i g_i=x_-$. Thus the action respects both the algebra and the prescribed central parameters. Each $e_i$ is projection onto the line spanned by $w_i$. The elements $E^r e_i$, $0\le r<p$, give the matrix units up to invertible scalars. They also span the localized algebra, since one can eliminate $F$, move $h$ to the right and reduce powers of $E$ modulo $p$. Hence the representation is an isomorphism onto the matrix algebra.

The extended reduced trace agrees there with the matrix trace, as can be checked over the fraction field. Thus $\trd(e_i)=1$ in the localization and hence in $B$, which embeds in its localization. For $i\ne j$, cyclicity gives $\trd(e_j u e_i)=\trd(e_i e_j u)=0$. These identities hold before any specialization, including when both shift powers subsequently vanish.

\smallskip
\emph{Step 2. Compute the pairing between opposite corners.}
Write $\mathcal W_B=\bigoplus_{i,j}e_j\mathcal W_B e_i$. The summand indexed by $(i,j)$ consists of operators from vertex $i$ to vertex $j$. The diagonal corner is $B e_i$, since a word returning to $i$ reduces to a polynomial in $h$ times a central shift power. If $i\ne j$, let $1\le r<p$ be the integer representing $j-i$. Proposition~\ref{gwa} shows that $e_j\mathcal W_B e_i$ is generated by
\[
 E^r e_i,\qquad F^{p-r}e_i.
\]
Indeed, mixed words reduce to pure powers, full turns contribute $x_+$ or $x_-$, and polynomials in $h$ act by scalars on each vertex.

Multiplication of corners is zero unless the intermediate indices agree. To have nonzero trace the product must also return to its starting vertex. Thus the only possible pairing is with the opposite corner $e_i\mathcal W_B e_j$. Use the reverse generators $F^r e_j,E^{p-r}e_j$ in that order. The two routes followed by their reverses give the products $U_{ij},U_{ji}$ of the edge scalars. Following two routes in the same direction gives a full turn. The trace block is therefore
\[
 \begin{array}{c|cc}
     &F^r e_j&E^{p-r}e_j\\ \hline
 E^r e_i& U_{ij}&x_+\\
 F^{p-r}e_i&x_-&U_{ji}
 \end{array}
 \qquad\text{with determinant }\ U_{ij}U_{ji}-x_+x_-=0.
\]
Its entries generate $J_{ij}$. Each diagonal corner gives the one-by-one block $(1)$.

We can also interpret $J_{ij}$ as the trace ideal of a module over the commutative ring $B$. Recall that the trace ideal of a $B$-module $M$ is the sum of the images of all $B$-linear maps $M\to B$. For a comparison with the description of trace ideals by matrix factorizations over hypersurfaces, see Faber \cite[Sect.~2.3]{Fab}.

To see this directly, put $x=x_+$, $y=x_-$, $U=U_{ij}$ and $V=U_{ji}$, so that $xy=UV$. Pairing with $E^{p-r}e_j$ identifies $e_j\W_B e_i$ with the ideal $I=(x,V)$ by the second column of the displayed matrix. Indeed, the map is an isomorphism after inverting $x$ by Step~1, and multiplication by $x$ remains injective on $\W_B$ by flatness over $Z$. Every $B$-linear map $I\to B$ is multiplication by a fraction $a/x$, where $a\in B$ and $aV\in(x)$. Reducing modulo $x$ and cancelling $V$ in the polynomial ring before imposing $UV=0$ gives $(x):V=(x,U)$. Hence the trace ideal of $I$ is
\[
 I\big(B+B\,U/x\big)=(x,V,U,y)=J_{ij}.
\]

\smallskip
\emph{Step 3. Compute all minors.}
The definition of $\MD_l$ permits independent row and column lists. The scalar extension of the ideal is the ideal of minors of the extended pairing, since expanding any two lists of $B$-linear combinations by multilinearity gives combinations of the original determinants. The same argument permits any generating lists of $\mathcal W_B$, without assuming they are bases.

Order the row list by corners and the column list by the corresponding opposite corners. The matrix is block diagonal with $p^2$ blocks indexed by ordered pairs. A minor can be nonzero only if it selects equally many rows and columns from each block. Selecting two from a block gives zero by Step~2. Hence a nonzero size-$l$ minor selects one entry from each of $l$ different blocks and is their product up to sign. Conversely every such selection occurs as a minor up to sign. Summing the resulting products of entry ideals gives the formula.

Finally, faithful flatness gives $IB\cap Z=I$ for every ideal $I$ of $Z$. For $l=p^2$ every block must occur, and the diagonal blocks contribute only units.
\end{proof}

In particular the ideals with $1\le l\le p$ are the unit ideal, since one may choose $l$ diagonal blocks. At a closed point the rank is the number of blocks with a nonzero entry. The next result relates this count to the simple modules.

\subsection{Simple modules and cyclic distances}
Fix a full central character $y$ and choose one scalar $s$ satisfying $s^p-s=H(y)$. All the symbols $x_+,x_-,g_i$ in the following statement denote their values at this point of the cover. Since the ground field is algebraically closed, the fiber of $\mathcal W_B$ at the chosen point is the original algebra $\mathcal W_y$.

There is a useful precedent for the dimension calculation. Gordon and Rumynin \cite[Proposition~6.11(i)]{GR} express the dimensions of graded simples in their $t(v)$ model by successive root gaps, omitting zero gaps. To compare the split case, suppose $x_+=x_-=0$ and all roots of $g$ lie in $s+\F_p$. In the variable $H_0=h-s$, the roots of $g(s+H_0)$ are the indices of the cuts. Up to translation and orientation, the positive gaps are the path sizes below. We give the argument for arbitrary fibers, including roots outside this orbit, and compute the coefficient of each simple trace using the idempotents of Theorem~\ref{ideals}.

\begin{thm}\label{gaps}
If $x_+\ne0$ or $x_-\ne0$, there is a unique simple $\mathcal W_y$-module up to isomorphism and its dimension is $p$. If $x_+=x_-=0$, remove the edge $i\to i+1$ whenever $g_i=0$. Let $b_1,\ldots,b_k$ be the numbers of vertices of the resulting paths, counting an isolated vertex as a path of size one. Then
\[
 \mathcal W_y/J(\mathcal W_y)\simeq
 \prod_{\nu=1}^k\operatorname{Mat}_{b_\nu}(\kk).
\]
In particular there is one simple module for each path, of dimension $b_\nu$. In both cases every coefficient of the specialized reduced trace is one and the trace rank is $\sum_\nu b_\nu^2$, where we take one part $p$ in the invertible case.
\end{thm}
\begin{proof}
\emph{Step 1. Construct the simple modules.}
If $x_+\ne0$, the matrix representation of Theorem~\ref{ideals} specializes to $\operatorname{Mat}_p(\kk)$. If $x_-\ne0$, use the reverse shift $F$ and recover $E=g(h-1)F^{-1}$. In either case the trace is the ordinary matrix trace.

Now suppose $x_+=x_-=0$. The product relation $\prod_i g_i=0$ ensures that at least one edge is cut. For each path $P$ take a vector space $V_P$ with basis $w_i$ for the vertices of $P$. Let $hw_i=(s+i)w_i$. On every retained edge of $P$ put
\[
 Ew_i=w_{i+1},\qquad Fw_{i+1}=g_i w_i.
\]
At a cut both arrows across the edge act by zero. Thus $FEw_i=g_iw_i$ and $EFw_i=g_{i-1}w_i$ also at the ends of the path. Both $p$th powers vanish because no path permits $p$ consecutive steps. These formulas define modules with the prescribed central character.

Within a path, every retained edge can be traversed in either direction with a nonzero coefficient. Composing these arrows with the projectors $e_i$ gives every matrix unit on $V_P$, acting by zero on the other paths. This proves that the joint representation
\[
 \mathcal W_y\longrightarrow\prod_P\operatorname{End}_{\kk}(V_P)
\]
is surjective. In particular the modules are simple and pairwise nonisomorphic, even for two paths of equal size.

\smallskip
\emph{Step 2. Prove that the list is complete.}
Let $I$ be the two-sided ideal of the fiber generated by $Ee_i$ and $Fe_{i+1}$ for all cut indices $i$. We show that $I^p=0$. Insert $1=\sum_i e_i$ between consecutive factors of a word. After evaluating the diagonal factors, the nonzero terms are scalar multiples of walks on the cycle. Each term representing a product of $p$ elements of $I$ has at least $p$ traversals of cut edges.

An immediate reversal along an edge contributes the scalar $g_i$. If that edge is cut the word vanishes. Otherwise removing the reversal preserves the number of cut traversals. After all reversals are removed, a surviving walk moves in only one direction. With at least $p$ steps it contains $E^p$ or $F^p$ and hence vanishes. This proves the nilpotence claim, including the case $p=2$ where the two edges are distinguished by their indices.

The representation in Step~1 kills $I$. Modulo $I$, a walk lies in a single path. Removing reversals leaves at most one reduced walk for each ordered pair of vertices in that path, including the stationary walk. Therefore
\[
 \dim_\kk(\mathcal W_y/I)\le\sum_P(\dim V_P)^2.
\]
Surjectivity gives the reverse inequality. The quotient by $I$ is consequently the displayed product of matrix algebras. Since $I$ is nilpotent and the quotient is semisimple, $I=J(\mathcal W_y)$.

\smallskip
\emph{Step 3. Recover every trace coefficient.}
By Section~9.1 the specialized trace factors through the semisimple quotient. Choose a vertex $i$ in $P$. The image of $e_i$ is a diagonal matrix unit in the factor for $P$ and is zero elsewhere. Its trace is therefore exactly the coefficient $c_{V_P}$ in \eqref{rank}. Step~1 of the proof of Theorem~\ref{ideals} gives $\trd(e_i)=1$. This determines all coefficients without dividing by any module dimension. Formula \eqref{rank} now gives the asserted rank.
\end{proof}

\subsection*{Reading the dimensions from the roots}
In the case $x_+=x_-=0$, the cut positions are exactly the indices $i$ for which $Q(-s-i)=0$. Repetition of a root at the same position gives only one cut. Choosing another solution $s+a$ translates the set of cut indices by $-a$ and hence rotates the cycle. The multiset of simple dimensions is independent of this choice.

More explicitly, list the cut indices by integer representatives $0\le i_1<\cdots<i_k<p$ and put $i_{k+1}=i_1+p$. The vertices following the cut at $i_\nu$ up to and including $i_{\nu+1}$ form a path of size $i_{\nu+1}-i_\nu$. In particular a single cut gives a simple module of dimension $p$. Two or more cuts give smaller simple modules, in agreement with the two-lift condition of Section~6.

For example, let $p=7$, $N=3$, $s=0$, $Q(u)=u(u+1)(u+4)$ and $x_+=x_-=0$. The cut indices are $0,1,4$. The three paths have vertex sets
\[
 \{1\},\qquad \{2,3,4\},\qquad \{5,6,0\}.
\]
The simple dimensions are $1,3,3$, and the trace rank is $1^2+3^2+3^2=19$. Thus $\MD_{19}$ does not vanish at the character and $\MD_{20}$ does. Equivalently, exactly $19$ of the ordered-pair blocks in Theorem~\ref{ideals} contain a unit locally, since those are the pairs of vertices in the same path.

The calculation also explains the two stages of the argument. The paths determine which minors vanish at each point. The products of the ideals $J_{ij}$ retain the equations before specialization, which is what allowed us to recover the powers in Corollary~\ref{gl2}.

\subsection{Prime decomposition of the entry ideals}
In this subsection the two subscripts in $J_{uv}$ refer to the vertices of an arc. The single subscript in $J_j$ continues to denote the size of a minor.
On the Artin--Schreier cover of Section~12 write $Q$ for the universal monic polynomial of degree $N\ge2$ with coefficients $q_1,\ldots,q_N$. Put $g_i=-Q(-s-i)$ for $i\in\mathbb F_p$ and
\[
 B=\kk[s,q_1,\ldots,q_N,x_+,x_-]/(x_+x_--\prod_i g_i).
\]
For $u\ne v$ let $D=[u,v)$ and $D'=[v,u)$ be the two complementary forward arcs.
\begin{prop}
The following decomposition of the entry ideal is irredundant, with prime factors of height three.
\[
 J_{uv}=(x_+,x_-,\prod_{i\in D}g_i,\prod_{l\in D'}g_l)
 =\bigcap_{i\in D,\ l\in D'}(x_+,x_-,g_i,g_l).
\]
\end{prop}
\begin{proof}
After imposing $x_+=x_-=0$ the product relation is redundant on both sides. Work in the coefficient ring with $s$ adjoined. Any $r\le N$ distinct evaluations can replace the last $r$ coefficients as coordinates, because the corresponding Vandermonde determinant is a nonzero constant. Thus each pair gives a polynomial quotient of dimension $N-1$. Distinct pairs give distinct primes, as one can choose a monic polynomial with exactly those two distinct roots among the evaluation points.

Locally at any closed point at most $N$ evaluations vanish. Discard unit factors and use the remaining evaluations as coordinates. A monomial belongs to every pair ideal precisely when its support contains every remaining index in $D$ or every remaining index in $D'$. This proves the identity, also when an arc has only units. Equal heights and distinctness prove irredundancy.
\end{proof}
This computes individual entries. Products and sums of these ideals in the minors formula can have further primary components.

\section{Primary components and associated primes for subregular clusters}
We work at a chosen lift on the cover of Section~12. Completion at this lift gives the same ring as completion at the original point. Our results include a matrix amplification by $h$, which repeats every ordered-pair block $h^2$ times. The unamplified case has $h=1$. If there is one subregular cluster and all other clusters are cyclic, Theorem~\ref{comparison} gives $h=d/p$, up to smooth parameters.

\subsection{Three cuts and a primary decomposition}
Start with the subregular algebra for $\gl_m$. Assume both central shifts vanish and exactly three distinct evaluations $g_i=-Q(-s-i)$ vanish on the Artin--Schreier cover in Section~12. Here $s$ is a chosen lift of the shift coordinate. Any repeated root at the same position counts once. The three evaluations are independent local coordinates by the Vandermonde minor on the last three coefficients of the monic polynomial $Q$. Absorb the product of the nonvanishing evaluations into a shift variable. The cover has the same completed local ring at a chosen lift, since it is \'etale with unchanged residue field. Hence
\[
 R=\kk[[\mathbf w,x,y,z_1,z_2,z_3]]/(xy-z_1z_2z_3).
\]
The $z_i$ are the three evaluations, $x,y$ the shifts up to units and $\mathbf w$ smooth coordinates. Set
\[
 K_i=(x,y,z_i,z_jz_k),\quad P_{ij}=(x,y,z_i,z_j),\quad
 H=(x,y,z_1,z_2,z_3)
 \qquad(\{i,j,k\}=\{1,2,3\}).
\]
Let the lengths of the three paths be $a,b,c$, summing to $p$. Label the cuts so the adjacent lengths at cuts $1,2,3$ are respectively $(a,b),(b,c),(c,a)$. Allow a matrix amplification of size $h$ of this algebra, with $h=1$ for the original problem. Put
\[
 r=h^2(a^2+b^2+c^2),\quad
 (B_1,B_2,B_3)=2h^2(ab,bc,ca),\quad B=B_1+B_2+B_3.
\]
By Theorem~\ref{ideals}, pairs of vertices within a path give $r$ unit blocks. Between the two paths adjacent to cut $i$, the complementary arcs give $K_i$ in both orders, hence $B_i$ blocks. Matrix units account for $h^2$. All these blocks have vanishing two-minors. For $1\le l\le h^2p^2$ put $t=\max(0,l-r)$. Using unit blocks first yields
\[
 J_lR=\sum_{\substack{0\le n_i\le B_i\\\sum n_i=t}}\prod_i K_i^{n_i}.
 \tag{C1}
\]
Here and below $J_l$ refers to the algebra being considered, including an amplification when specified.

\begin{prop}
With $u_+=\max(u,0)$, a primary decomposition after omitting zero powers is
\[
 \boxed{J_lR=H^t\cap
 P_{12}^{(t-B_3)_+}\cap P_{13}^{(t-B_2)_+}\cap P_{23}^{(t-B_1)_+}.}
 \tag{C2}
\]
All exponents denote ordinary powers. Every displayed factor of positive exponent is indispensable.
\end{prop}
\begin{proof}
Each chosen factor contributes one to the $H$-order and all but at most $B_k$ contribute one to the $P_{ij}$-order. This proves inclusion in the right side.

Expand in monomials $x^u y^v z^\nu$ with $uv=0$, using $xy=z_1z_2z_3$. Reduction converges and the normal form is unique, for example by the monomial embedding in the next subsection. The $H$-degree increases when replacing $xy$ and the $P_{ij}$-degree stays unchanged. Thus the conditions on a normal monomial are exactly
\[
 u+v+\sum\nu_i\ge t,\qquad
 u+v+\nu_i+\nu_j+B_k\ge t\quad(i<j).
\]
We count how many distinct positions in (C1) can be filled by the $z$ variables alone. The maximum is
\[
 L=\min\left(B,\ \sum\nu_i,\ \min_{i<j}(\nu_i+\nu_j+B_k)\right).
\]
The upper bounds follow by counting available slots, variables and pairs. First fill $\min(\nu_i,B_i)$ slots of type $i$ by $z_i$ for each $i$. If no type has a deficit this reaches $B$. If all three have a deficit this reaches the total degree. With exactly two deficient types $i,j$ it reaches $\nu_i+\nu_j+B_k$. With just one deficient type $i$, fill
$\min(B_i-\nu_i,\nu_j-B_j,\nu_k-B_k)$ further slots using $z_jz_k$. The resulting count is exactly $L$.

The inequalities give $L\ge(t-u-v)_+$. Retain that many filled slots and supply the rest from $x,y$, which occur in every $K_i$. This proves membership in (C1). Closedness of ideals handles infinite series.

The associated graded ring for $P_{ij}$ is a polynomial ring over $\kk[[\mathbf w,z_k]]$ in four variables modulo $XY-z_k Z_iZ_j$, a domain by primitivity and irreducibility. Thus orders add and the powers are primary. For $H$ the graded relation is $XY=0$, but every element outside $H$ has degree-zero term a nonzero element of $\kk[[\mathbf w]]$ acting injectively on each graded piece. This suffices for primaryness.

For $t>0$, the monomial $x^{t-1}$ meets every pair bound but misses $H^t$. For a positive bound at $P_{ij}$, the monomial $z_k^t$ meets all other bounds and misses that one. This proves irredundancy.
\end{proof}
\subsection*{Example}
At $p=7$, take the cuts $0,1,4$ from Section~12 with $(a,b,c)=(1,3,3)$ and $h=1$. After labeling by adjacent paths as above, $r=19$ and $(B_1,B_2,B_3)=(6,18,6)$. Thus
\[
 J_{20}R=H,\qquad
 J_{49}R=H^{30}\cap P_{12}^{24}\cap P_{13}^{12}\cap P_{23}^{24}.
\]
In particular $x^{29}$ passes the three generic branch tests and fails the test at their common intersection. Thus $H$ is embedded for $J_{49}R$, whereas it is the unique minimal prime for $J_{20}R=H$. This differs from independent double clusters, whose top ideal is a product of powers in disjoint variables by Theorem~\ref{sep}.

\subsection{All cut strata for a single subregular cluster}
Now let $q\ge2$ be the number of distinct cuts, indexed cyclically by $[q]$. The same coordinate argument gives
\[
 R=\kk[[\mathbf w,x,y,z_1,\ldots,z_q]]/(xy-\prod_i z_i).
\]
For $S\subseteq[q]$ with $|S|\ge2$ let $H_S=(x,y,z_i:i\in S)$. The paths obtained by retaining just the cuts in $S$ have lengths $a_\nu(S)$, and write $\rho(S)=h^2\sum_\nu a_\nu(S)^2$. Write $\operatorname{Ass}$ for associated primes of the quotient module.

\begin{thm}\label{allcuts}
For $1\le l\le h^2p^2$,
\[
 \boxed{\operatorname{Ass}_R(R/J_lR)=
 \{H_S: |S|\ge2,\ l>\rho(S)\}.}
 \tag{C3}
\]
In particular at top size there are $2^q-q-1$ associated primes. Those with $|S|=2$ are minimal and every larger one is embedded.
\end{thm}
\begin{proof}
We first bound the possible primes by an explicit primary decomposition algorithm. Work first with polynomial variables and the relation $xy=\prod z_i$. Map into $T=\kk[A_i,B_i:1\le i\le q]$ by
\[
 x\mapsto\prod A_i,\qquad y\mapsto\prod B_i,\qquad z_i\mapsto A_iB_i.
\]
Here $B_i$ names a variable only in this construction. The monomials with no factor $xy$ have distinct images. Give $T$ the grading by $\mathbb Z^q/\mathbb Z(1,\ldots,1)$ assigning opposite coordinate degrees to $A_i,B_i$. A monomial of degree zero has all exponent differences equal, so is in the image. Projection onto degree zero is a module retraction. Thus extension to $T$ followed by contraction recovers any ideal in the source.

Form the products of $l$ distinct block entries as ideals, as in Theorem~\ref{ideals}, with $h^2$ copies of each block. Each entry ideal is generated by $x,y$ and the two complementary arc monomials, allowing a unit. Extend the resulting sum to $T$. For a primary decomposition of this monomial ideal, take the maximal excluded exponent vectors in the coordinatewise order, allowing infinity. In coordinate $i$ one need only use integers below the largest generator exponent there and infinity. For each such vector $v$ take the ideal generated by $U_i^{v_i+1}$ for all finite coordinates, where $U$ lists the $2q$ variables. Their intersection is the given ideal, since an excluded exponent lies below a maximal excluded vector. Each ideal is primary by truncating the selected variables over the remaining polynomial domain.

Contract each component. Contraction preserves primaryness for proper contractions. In the proper case the extended ideal $J_lT$ contains the images of $x^l,y^l$, so every contracted radical contains $x,y$ and exactly the $z_i$ for which at least one of $A_i,B_i$ lies in the coordinate prime. This is a prime $H_S$. With at most one cut every block contains a unit after localization, excluding $|S|\le1$. Adjoin smooth variables, localize at the origin and complete. Each primary component stays primary. The quotient by its radical is a polynomial ring in the remaining coordinates before localization, with domain completion. More explicitly, flat base change for associated primes gives just the extended radical. This also gives a finite, possibly redundant, procedure for the actual primary components.

At $H_S$ the evaluations outside $S$ are units. Exactly $\rho(S)$ blocks are units by the path count. If $l\le\rho(S)$ the ideal becomes the unit ideal. Otherwise set $t=l-\rho(S)$. In $R_{H_S}$ the ideal lies in $H_S^t$ and contains $x^t$. It does not contain $x^{t-1}$, as seen by setting $y$ and all $z_i$ in $S$ equal to zero. For each $i\in S$ an arc between the adjacent vertices across cut $i$ isolates that cut. Its nonunit block contains $z_i$. Thus $z_i x^{t-1}$ is in the ideal by using any $t-1$ other nonunit blocks. The same argument gives $y x^{t-1}$ and $x^t$. Hence the class of $x^{t-1}$ has annihilator precisely the local maximal ideal. Localization of associated primes proves (C3).
\end{proof}

For a proper ideal, the minimal primes are precisely the inclusion-minimal subsets satisfying (C3). The case $q=2$ reduces to powers of the node ideal. For $q\ge4$ the algorithm does not assume that all components are ordinary powers. Complementary arcs from different pairs can cross. The result is local, and distinct primes in a completion may represent branches of one global prime.

\subsection*{Four cuts in characteristic five}
Consider the subregular algebra for $\gl_4$ with $p=5$ and $h=1$. Take $s=0$, $x_+=x_-=0$ and
\[
 Q(u)=u(u+1)(u+2)(u+3).
\]
Index the cuts by their positions $0,1,2,3$ in $\F_5$. Indeed, $g_i=-Q(-i)$ vanishes at these four indices and $g_4$ is a unit in the completed local ring. The path lengths are $1,1,1,2$, so $1^2+1^2+1^2+2^2=7$ of the $25$ ordered pairs give unit blocks. Thus $J_{14}R$ requires seven further blocks after using all the unit blocks.

To apply Theorem~\ref{allcuts}, retain only the cuts in $S$ and compute the cyclic gaps anew. For example, $\{0,1\}$ gives lengths $1,4$ and threshold $17$, whereas $\{0,2\}$ gives lengths $2,3$ and threshold $13$. The strict inequality $14>\rho(S)$ holds only for the second of these pairs. The table lists all possibilities, with the lengths given up to order. In the last column we give the class in $(R/J_{14}R)_{H_S}$ annihilated precisely by the local maximal ideal, as constructed in the proof of Theorem~\ref{allcuts}. A dash means that the localized quotient is zero.
\[
\begin{array}{lccc}
\toprule
 S & \text{Lengths} & \rho(S) & \text{Socle class}\\
\midrule
 \{0,1\},\ \{1,2\},\ \{2,3\} & 1,4 & 17 & \text{---}\\
 \{0,2\},\ \{0,3\},\ \{1,3\} & 2,3 & 13 & 1\\
 \{0,1,2\},\ \{1,2,3\} & 1,1,3 & 11 & x^2\\
 \{0,1,3\},\ \{0,2,3\} & 1,2,2 & 9 & x^4\\
 \{0,1,2,3\} & 1,1,1,2 & 7 & x^6\\
\bottomrule
\end{array}
\]
For instance, at $H_{\{0,1,3\}}$ there are nine unit blocks. Five nonunit blocks are needed, so $x^4$ survives in the quotient. Multiplication by $x$ or $y$ supplies a fifth factor. Multiplication by any of $z_0,z_1,z_3$ does the same, since an adjacent pair across the corresponding cut supplies that evaluation and four other blocks can supply $x^4$.

The three primes $H_{\{0,2\}},H_{\{0,3\}},H_{\{1,3\}}$ are minimal. Every three-element subset contains at least one of these pairs. Thus all four triple primes and the prime of the full set are embedded. In particular $R/J_{14}R$ has three minimal primes and five embedded primes, even though $14$ is well below the top size $25$.

\subsection*{Transfer to a general pyramid}
Suppose that exactly one eigenvalue cluster is subregular of size $m$ and all remaining clusters are cyclic. For the latter, the local finite $W$-algebra of regular nilpotent type has PI degree one. Its completed center contributes only smooth variables. Theorem~\ref{comparison} therefore identifies the ideals with those for the subregular cluster amplified by $h=d/p$. In particular, the thresholds in Theorem~\ref{allcuts} are multiplied by $(d/p)^2$ relative to the unamplified calculation. Adjoining the smooth variables preserves the displayed components since their prime quotients remain domains and the extension is flat. When several subregular clusters occur, the matrix calculation instead uses the tensor product of the respective arc blocks. In particular, a rank threshold for one cluster alone no longer specifies the full ideal.

\subsection*{AI methodology}

During the development and preparation of this manuscript,
the authors used ChatGPT (OpenAI) to explore mathematical
ideas and proof strategies, develop and examine mathematical
arguments, assist with computational checks and literature
searches, and draft and refine the exposition.
The authors have independently reviewed the mathematical
arguments and verified the claims and references.
They assume full responsibility for the originality,
correctness, and integrity of the manuscript.


\begin{thebibliography}{99}
\bibitem{BMP} T. Brazelton, S. McKean and S. Pauli, \emph{B\'ezoutians and the $\mathbb A^1$-degree}, \href{https://msp.org/ant/2023/17-11/ant-v17-n11-p05-p.pdf}{Algebra Number Theory \textbf{17} (2023), no.~11}.
\bibitem{BGram} K. A. Brown and I. Gordon, \emph{The ramification of centres: Lie algebras in positive characteristic and quantised enveloping algebras}, Math. Z. \textbf{237} (2001), no.~4. \href{https://arxiv.org/abs/math/9911234}{arXiv:math/9911234}.
\bibitem{BG} K. A. Brown and I. Gordon, \emph{Poisson orders, symplectic reflection algebras and representation theory}, J. Reine Angew. Math. \textbf{559} (2003), 193--216. \href{https://arxiv.org/abs/math/0201042}{arXiv:math/0201042}.
\bibitem{BY} K. A. Brown and M. T. Yakimov, \emph{Azumaya loci and discriminant ideals of PI algebras}, Adv. Math. \textbf{340} (2018), 1219--1255. \href{https://arxiv.org/abs/1702.04305}{arXiv:1702.04305}.
\bibitem{PT} K. A. Brown and M. T. Yakimov, \emph{Poisson trace orders}, \href{https://arxiv.org/abs/2211.11660}{arXiv:2211.11660}.
\bibitem{CPWZ} S. \c Ceken, J. H. Palmieri, Y.-H. Wang and J. J. Zhang,
\emph{The discriminant criterion and automorphism groups of quantized algebras},
\href{https://arxiv.org/abs/1402.6625}{arXiv:1402.6625}.
\bibitem{CGWZ} K. Chan, J. Gaddis, R. Won and J. J. Zhang,
\emph{Reflexive hull discriminants and applications},
\href{https://arxiv.org/abs/2104.11062}{arXiv:2104.11062}.
\bibitem{Fab} E. Faber, \emph{Trace ideals, normalization chains, and endomorphism rings}, Pure Appl. Math. Q. \textbf{16} (2020), no.~4, 1001--1025. \href{https://arxiv.org/abs/1901.04766}{arXiv:1901.04766}.
\bibitem{GTmin} S. M. Goodwin and L. Topley, \emph{Minimal dimensional representations of reduced enveloping algebras for $\mathfrak{gl}_n$}, Compos. Math. \textbf{155} (2019), 1594--1617; \href{https://arxiv.org/abs/1805.01327}{arXiv:1805.01327}.
\bibitem{GTM} S. M. Goodwin and L. Topley, \emph{Modular finite $W$-algebras}, Int. Math. Res. Not. IMRN (2019), no. 18, 5811--5853.
\bibitem{GT} S. M. Goodwin and L. Topley, \emph{Restricted shifted Yangians and restricted finite $W$-algebras}, Trans. Amer. Math. Soc. Ser. B \textbf{8} (2021), 190--228; \href{https://arxiv.org/abs/1903.03079}{arXiv:1903.03079}.
\bibitem{GTW} S. M. Goodwin, L. Topley and M. Westaway, \emph{Parabolic induction for modular finite $W$-algebras}, \href{https://arxiv.org/abs/2606.21280}{arXiv:2606.21280}.
\bibitem{GR} I. Gordon and D. Rumynin, \emph{Subregular representations of $\mathfrak{sl}_n$ and simple singularities of type $A_{n-1}$}, \href{https://arxiv.org/abs/math/0101123}{arXiv:math/0101123}. Numbering follows the preprint.
\bibitem{H} W. Hardesty, \emph{Explicit calculations in an infinitesimal singular block of $SL_N$}, \href{https://arxiv.org/abs/1805.04614}{arXiv:1805.04614}. Numbering follows the preprint.
\bibitem{JAG} J. C. Jantzen, \emph{Representations of Algebraic Groups}, second edition, Mathematical Surveys and Monographs \textbf{107}, American Mathematical Society, 2003.
\bibitem{J} J. C. Jantzen, \emph{Representations of Lie algebras in prime characteristic}, \href{https://users-math.au.dk/jantzen/mntrl.pdf}{lecture notes}, Sect.~7.4.
\bibitem{Kat} N. M. Katz, \emph{Nilpotent connections and the monodromy theorem: applications of a result of Turrittin}, Publ. Math. Inst. Hautes \'Etudes Sci. \textbf{39} (1970), 175--232. \href{https://www.numdam.org/item/PMIHES_1970__39__175_0/}{Numdam}.
\bibitem{Kry} Ya. S. Krylyuk, \emph{The Zassenhaus variety of a classical semisimple Lie algebra in finite characteristic}, \href{https://doi.org/10.1070/SM1987v058n02ABEH003115}{Math. USSR-Sb. \textbf{58} (1987), 477--490}.
\bibitem{MR} I. Mirkovi\'c and D. Rumynin, \emph{Centers of reduced enveloping algebras}, \href{https://doi.org/10.1007/PL00004719}{Math. Z. \textbf{231} (1999), 123--132}.
\bibitem{NTY} B. Nguyen, K. Trampel, and M. Yakimov, \emph{Noncommutative discriminants via Poisson primes}, Adv. Math. \textbf{322} (2017), 269--307.
\bibitem{I} B. Nguyen and P. Senesi, \emph{Poisson structures on the centers of modular Yangians}, \href{https://arxiv.org/abs/2612.37960}{arXiv:2612.37960} (2026).
\bibitem{SZ} B. Shu and Y. Zeng, \emph{Centers and Azumaya loci for finite $W$-algebras in positive characteristic}, Math. Proc. Cambridge Philos. Soc. \textbf{173} (2022), 35--66.
\bibitem{SZ26} B. Shu and Y. Zeng, \emph{On the Zassenhaus varieties of finite $W$-algebras in prime characteristic}, Math. Proc. Cambridge Philos. Soc. \textbf{181} (2026), 1095--1115; \href{https://arxiv.org/abs/2603.06940}{arXiv:2603.06940}.
\bibitem{Tik} A. Tikaradze, \emph{Ideals in deformation quantizations over $\mathbb Z/p^n\mathbb Z$}, J. Pure Appl. Algebra \textbf{221} (2017), no.~1, 229--236. \href{https://arxiv.org/abs/1504.04886}{arXiv:1504.04886}.
\bibitem{BV} W. Bruns and U. Vetter, \emph{Determinantal Rings}, Lecture Notes in Mathematics \textbf{1327}, Springer, 1988.
\end{thebibliography}
\end{document}